\documentclass{article}
\usepackage[english]{babel}
\usepackage[a4paper,top=2cm,bottom=2cm,left=3cm,right=3cm,marginparwidth=1.75cm]{geometry}
\usepackage{amsmath, amsthm, amsfonts, amssymb, amscd}
\usepackage{mathrsfs}
\usepackage{graphicx}
\usepackage{color}
\usepackage[colorlinks=true,hypertexnames=false,linkcolor=blue,citecolor=blue, backref=page]{hyperref}
\usepackage{tikz,pgfplots}
\usetikzlibrary{arrows}
\usepackage{newclude}
\usepackage{setspace}
\usepackage{enumitem}
\usepackage{latexsym}
\usepackage{verbatim}
\usepackage{cite}
\usepackage[noblocks]{authblk}
\usepackage[utf8]{inputenc}
\pdfoutput=1
\advance \textheight by \topskip
\numberwithin{equation}{section}
\newtheorem{teo}{Theorem}
\newtheorem*{teo*}{Theorem}

\newtheorem{prop}{Proposition}[section]
\newtheorem{thm}[prop]{Theorem}
\newtheorem{lem}[prop]{Lemma}
\newtheorem{obser}[prop]{Remark}

\newtheorem{defi}[prop]{Definition}
\newtheorem{assu}[prop]{Assumptions}
\usepackage{fancyhdr}
\makeatletter
\renewenvironment{proof}[1][\proofname]{\par
\pushQED{\qed}%
\normalfont \topsep6\p@\@plus6\p@\relax
\trivlist
\item\relax
{\bfseries
#1\@addpunct{.}}\hspace\labelsep\ignorespaces
}{%
\popQED\endtrivlist\@endpefalse
}
\makeatother
\def\ackname{Acknowledgements}%
\newenvironment{ack}[1][\ackname]%
{\ifx#1\empty\else\subsection*{#1.}\fi\par}
{\par}
\usepackage{cancel}
\usepackage[normalem]{ulem}
\newcommand\redst{\bgroup\markoverwith{\textcolor{red}{\rule[0.5ex]{2pt}{0.7pt}}}\ULon}
\newcommand\bluest{\bgroup\markoverwith{\textcolor{blue}{\rule[0.5ex]{2pt}{0.7pt}}}\ULon}

\usepackage[textwidth=2.7cm, color=red!20]{todonotes}
\newcounter{nota}[section]
\newcommand{\nota}[3][]{\refstepcounter{nota}{\todo[linecolor=blue!40,backgroundcolor={blue!20!},size=\footnotesize]{\blk{\textbf{{#1}{#2}[\thesection.\thenota]:}~{#3}}}}}
\renewcommand{\nota}[3][]{}
\newcommand{\notaIL}[3][]{\refstepcounter{nota}{\todo[linecolor=blue!40,backgroundcolor={blue!20!},size=\footnotesize,inline]{\blk {\textbf{{#1}{#2}[\thesection.\thenota]:}~{#3}}}}}
\renewcommand{\notaIL}[3][]{}
\newcommand{\notaML}[3]{\refstepcounter{nota}{\todo[linecolor=black,inline,caption={\textbf{{#1}[\thesection.\thenota]:} #2},backgroundcolor={blue!20!},size=\footnotesize]{\blk  {\textbf{{#1} [\thesection.\thenota]:}~{#3}}}}}
\renewcommand{\notaML}[3]{}
\newcommand{\obs}{}
\newcommand{\att}{\color{red}}
\newcommand{\blk}{\color{black}}

\newcommand{\graf}{\operatorname{graf}}
\usepackage{xparse}
\NewDocumentCommand{\hess}{om}{%
\IfNoValueTF{#1}
{{\rm Hess} (#2)} {{\rm Hess} (#2) \Big\lvert _{#1}} 
}
\usepackage{yhmath}
\usepackage{mathtools}
\newcommand{\toi}{\mathrel{ \tikz[baseline=-0.5ex]{
  \draw[->](0.05,-0.05) arc[start angle=-90, end angle=90, x radius=0.85em, y radius=0.7ex];
}}}

\newcommand{\ordem}{ o }

\newcommand{\x}{{\tt x} }
\newcommand{\minus}{\scalebox{0.6}[1.0]{$-$}}
\newcommand\restric[2]{ {
	\left.\kern-\nulldelimiterspace %automaticamente reescala com \right 
	#1 % a função
	\vphantom{\big|} %pretende ser um pouco maior
	\right|_{#2}
	}}
\makeatletter
\let\@fnsymbol\@arabic
\makeatother
\title{(Non) integrability of circular billiards on general surfaces}
\author{S. Oliffson Kamphorst\thanks{Departamento de Matem\'atica, UFMG, Brasil},
S. Pinto-de-Carvalho$^1$
and C. H. Vieira Morais\thanks{Departamento de Matem\'atica, UFES, Brasil}
}
\date{}
\begin{document}
\maketitle

\begin{abstract}
%As ideias principais aqui sao: como construir um exemplo (mantendo o circulo) + Melnikov,a definicao de circulo.

It is well known that elliptic billiards are integrable, and a convex billiard is totally integrable if and only if it is a geodesic circle.
These facts hold on surfaces of constant curvature.
In this work, we address the question of integrability of circular billiards on more general surfaces and show that, in this setting, geodesic circles are typically not totally integrable. 
To reach this conclusion, we investigate the effect on the billiard dynamics of perturbing the ambient metric to obtain nearby geodesic circles.
To state our results, we specify the geodesic circles under consideration and define what it means for one circle to be close to another.

\end{abstract}
\section{Introduction}

\notaIL{Syok}{Reescrever tendo em conta outro artigo}

{The billiard problem  is the motion  free motion of a particle inside a bounded region and undergoing elastic collisions at the boundary.}
Convex billiards were introduced by Birkhoff \cite{birkhoff1927} as simple examples of Hamiltonian systems exhibiting rich dynamics, strongly depending of the shape of the boundary.
To describe the time evolution of a particle in a billiard it is convenient to use a two dimensional conservative map between the collisions. 
The two variables correspond to the point of impact at the boundary and the direction of motion when leaving it 
and the phase space where the map acts is a cylinder. 
 
A conservative map of the cylinder is said to be {\it totally integrable} 
%\nota{Syok}{def: ver apendice B}
if any point of its phase space  is contained in a rotational (wraps around the cylinder) invariant curve \cite{bialy1993convex,arnaud2023weak}
This definition is related to the more general concept of complete integrability in Hamitonian systems \cite{arnold}.
The planar circular billiard is a classical example of totally integrable map.
It was proved by Bialy \cite{bialy1993convex,wojtkowski1994two,desimoi2026} that the converse is also true: 
if a convex billiard in the plane  is totally integrable  then its boundary is a circle.
These results also hold in the hyperbolic plane and in the (hemi)sphere  \cite{bialy2013hopf}:
A convex billiard on a constant curvature surface is  totally  integrable if and only its boundary is a geodesic circle.

It is also well known that the billiard inside an ellipse is integrable: every point in the phase space lies on an invariant curve, although some of these curves are not of the rotational type.
As for the converse, no other convex integrable billiard is known. This is in fact the statement of the famous Birkhoff conjecture dating from 1927, which, despite significant progress and proofs in various particular cases, remains an open problem.
The status of this problem on surfaces of constant curvature remains the same; namely, elliptical billiards are conjectured to be the only integrable ones.
Concerning more general surfaces,  much less is known and even the totally integrability is an open problem. 
In a more general setting, the question emerges whether geodesic circles are integrable, or whether a totally integrable billiard is necessarily a geodesic circle.
In a previous work \cite{circulo} we addressed the first point, exhibiting examples of circular geodesic billiards that are not totally integrable.
As for the second point, it does not seem clear that, given an arbitrary surface, a convex integrable billiard even exists on it.

Our strategy to break integrability presented in \cite{circulo} is to perturb the Euclidean metric  inside the unit disk, while keeping the geodesic distance to the center fixed, and detect the destruction an invariant curve using the Melnikov potential \cite{ramirez2006break}.
It is clear that the construction presented there to break up a resonant invariant curve may be generalized to geodesic circles in arbitrary surfaces, producing more non integrable ones.
This naturally raises the question of their abundance and so
the point we address here is how frequent among geodesic circles are the non integrable ones when considering different surfaces or different circles on the same surface,
which are essentially two ways of posing the same problem. To tackle this point, we characterize a geodesic circle by the metric defining it, which enables us to introduce the space of geodesic circles and endow it with a suitable  $C^2$ topology.
In this context ,
our Main Theorem states that {\em total integrability is a closed and nowhere dense property among geodesic circles}.

Our characterization of geodesic circles on general surfaces is given in Section~\ref{sec:circulos} via Definition~\ref{def:circle}.
By representing every geodesic circle as a unit circle in an open subset of ${\mathbb R}^2$
endowed with an appropriate metric, we can study the collection of geodesic circles through the associated collection of metrics.
This identification is key to our approach, as it allow us to treat all geodesic circles within a unified framework. It also gives a natural definition of distance between geodesic circles, through the $C^2$ distance between the metrics.

%%%%%%%%%%%%%%%%%%%%%%%%%%%%%%%%

In Section~\ref{sec:densidade} we generalize the construction presented in \cite{circulo}:
given an integrable geodesic circle, we can define a new metric arbitrarily close to the original one, 
such that a specific invariant curve of periodic orbits is broken. 
Theorem~\ref{teo:n.integravel.denso}, proven here, reads that non integrability is a dense property among geodesic circles.
This is where the Melnikov potential intervenes, following the ideas in \cite{ramirez2006break, pinto2013non,circulo}. 
However, our computations are somewhat simpler, as we can define a new metric without affecting the circular boundary.
The actual proof relies then on the derivative of the metrics with respect to the perturbation parameter, obtained in Appendix~\ref{sec:distancia} where we investigate how geodesics and geodesic distances change with smooth variations of the metric. This constitutes the technical pillar of our results, as it enables us to address general surfaces.
%%%%%%%%%%%%%%%%%%%%%%%%%%%%%%%%%%%

To complete the proof of our Main Theorem, Section~\ref{sec:fechado} deals with the convergence of a sequence of integrable geodesic circles obtained by a sequence of metrics.
We approach this problem by investigating the sequence of twist maps and proving that if the elements of the sequence are totally integrable so is the limit. This translates into our Theorem~\ref{teo:fechado}. 
The idea of the proof is that the invariant curves of the maps of the sequence give rise to invariant curves of the limit map. 
As the distance function is a generating function for the billiard map, the results of Appendix~\ref{sec:distancia} provide the necessary regularity of the maps and so of the invariant curves, via Birkhoff's Theorem. 
Once uniform regularity is obtained, the existence of the limit curves follows from the Arzela-Ascoli Theorem. 
Background information on rotational invariant curves of integrable twist maps is presented in
Appendix~\ref{sec:appb} where we give a proof that rational invariant curves are resonant and are of the same diferentiability as the map.

%{\obs Before closing this work we present some final remarks (Section~\ref{sec:conclusao}) commenting on the role of our results in the context of the Birkhoff's conjecture for convex billiards and pointing to some new problems and open questions.}

In summary, given that on surfaces of constant curvature a convex billiard is totally integrable if and only if it is a circle, our work shows that, in more general settings, the situation is much more complicated and circular billiards are typically not integrable. As for the converse, althoug 
examples of totally integrable geodesic circles occur naturally on surfaces possessing rotational symmetry \cite{oticos},
the question remains as to which properties a metric should satisfy for the billiard inside a geodesic disk to be totally integrable.

\section{Geodesic Circles}

\label{sec:circulos}

%%%%%%%%%%%%%%%%%%%%%%%%%%%%%%%%%%%%%%

The underlying idea to treat general circles in a unifying framework  is that a geodesic circle can be pictured as the unit circle, while the information on the surface is carried by the corresponding representation of the geodesics inside it. 
The surfaces we consider here are totally
normal neighborhoods contained in complete two dimensional  Riemmanian manifolds
as defined in \cite{morais2024twist} (also called uniformly normal neighborhoods \cite{lee2006riemannian}).
A geodesic disk of radius $R$ and center ${c}$ in such a surface, is the set of points  whose geodesic distance from $c$, as induced by the metric of the manifold, is less or equal to $R$ \cite{whittemore}.
Using the exponential map at the center of the disk, the we can identify the totally normal neighborhood to a subset of ${\mathbb R}^2$ 
and the geodesic disk to the unit disk in it. This identification justifies the following definition

\notaIL{ChGPT}{I strongly recommend changing notation $D$ for the unit disk instead of $U$ - OK}

\begin{defi} 
\label{def:circle} 
Let $ {\mathcal U} \subset  \mathbb R^2$ be an open set containing
the set 
$$D = \{(x,y) \in \mathbb R^2|\, x^2+ y^2 \leq 1\}% \subset {\mathcal U}
$$
and endowed with a 
${\mathcal C}^\infty$ Riemannian metric $g$ such that  $ {\mathcal U} $ is a totally normal neighborhood.
If $D$ is a geodesically convex disk with respect to the metric $g$ we will say that its boundary is a (geodesic) {circle} and denote it by $C(g)$.
We will refer to the set $D$ as the {unit disk} when no notion of metric is involved, and as a (geodesic) disk $(D,g)$ otherwise.  According to this terminology, in the same context, we will refer to the set $\partial D$ as the {unit circle}.
The radius and center of the circle $C(g)$ are defined by
the geodesic disk $(D,g)$. It is implicit that when the metric $g$ is mentioned the circle is a geodesic circle and the disk a geodesic disk.
\end{defi}

As a matter of fact,
upon any parametrization, the totally normal neighborhood is mapped onto an open subset of ${\mathbb R}^2$ and the geodesic disk onto a compact set in it. A further diffeomorphism maps  the neighborhood to  the open set ${\mathcal U}$ and the original geodesic disk to the unit disk $D$. 
We observe that the above Definition~\ref{def:circle} includes all convex
geodesic circles in  arbitrary surfaces (totally normal neighborhoods).
Since our goal is to study the dynamics in geodesic circles, this approach has the advantage of allowing us to focus on the metric and, consequently, on the geodesics within the disk, while avoiding issues related to the global topology of the surface, which are not relevant for our purposes.
In particular, specifying the open set $\mathcal U$, which in certain sense represents the surface, is then unnecessary in our approach. It is enough to assume that the metric $g$ is defined and smooth on an open subset of the plane containing  the unit disk $D$.  
Such an assumption is always possible and we will refer to an open set $\mathcal U$ satisfying these properties only when necessary.

The characterization of
geodesic circles by the metric naturally induces a notion of distance, and thus a topology, in the set of all circles, without the need for more sophisticated concepts of distances between manifolds.
We say that the circles  $C_1 = C(g_1)$ and $C_2 = C(g_2)$ are related if 
$\restric {g_1}{ D} = \restric{g_2}{D}$. We will denote by $\mathbf C$ the quotient set of all circles under this equivalence relation.
{Strictly speaking, $\mathbf C$ is the set of metric representations of convex geodesic circles on suitable surfaces.}
Nevertheless and having this in mind, we will refer to $\mathbf C$ as
{the set of circles},
and we will call an equivalence class also a circle.

\notaML{Syok}{C}{sobre o conjunto dos circulos: queremos fazer um comentario sobre o que (nao sabemos) sobre a estrutura deste conjunto? eh um subconjunto dos conjunto de todas as metricas!! {\bf NÃO}}
\notaIL{ChGPT}{If C is intended to be a genuine space of geometric circles, then the topology should be independent of the chosen exponential coordinates.}

We will say that two circles are close 
if the corresponding metrics restricted to the unit disk $D$
are close 
in the $\mathcal C^2$ topology: 
\begin{defi} \label{def:converg-circ}
Given two circles  $C_1  = C( g_1)$ and  $ C_2 =  C (g_2)$, the distance between them is defined by
$$ {\mathbf d}( C_1, C_2) = \| g_1 - g_2\|_2 := \sup_{u \in D} \left\{ \| g_1(u) -g_2(u)\| , \|  dg_1(u) - dg_2(u)\| , \| d^2g_1(u) - d^2_2(u)\|  \right\}$$
    Here, $d^j g$ stands for the $j$-th derivative of $g$ and $\| \cdot \|$ is the operator norm induced by the Euclidean norm of $\mathbb R^2$, i.e. $\| \cdot \|_2$ is the $\mathcal C^2$ norm in the set $D$. 
\end{defi}

\notaML{ChGPT}{sobre o espaco}{
Is d actually a metric on C?
This is probably true after quotienting by equality on $D$, but it should be stated and proved. In particular, the authors should explicitly verify:
\begin{enumerate}
\item well-definedness on equivalence classes;
\item positive definiteness;
\item triangle inequality;
\item that the set under consideration is actually the intended topological space.
\end{enumerate}
This matters because "closed" and "nowhere dense" are statements about this topology.
}
At this point, we notice that the correspondence between a geodesic circle and its representation as an unit disk as in 
Definition~\ref{def:circle} is not unique, as it depends on the parametrization of the surface. As a consequence, different representations of the same geodesic circle may not even be close to each other in the sense of Definition~\ref{def:converg-circ}.
Despite this, the definition still captures the {\em relationship between close Riemannian manifolds} \cite{tao}, which suffices for our purposes.

%%%%%%%%%%%%%%%%%%%%%%%%%%%%%%%%%%%%%%%%%%
Given a circle $C(g)$, the billiard motion inside it is determined by the generating function, which is the geodesic distance between two points on the boundary. 
From the point of view of the billiard dynamics, the metric gives all the relevant information, as the trajectories between impacts are defined by the geodesics and the focusing properties at reflexions at the boundary are determined by the geodesic curvature of the circle.
%%%%%%%%%%%%%%%%%%%%%%%%%
Although different parameterizations of the surface of the same geodesic circle may lead to different representations in ${\mathbb R}^2$, the dynamics of the billiards in these circles are clearly conjugated.

%%%%%%%%%%%%%%%%%%%%%%%%%%%%%%%%%%%%%%%
We will say that a circle $C(g)$  is integrable if the billiard map defined in 
the geodesic disk $(D,g)$ is totally integrable. 
{\obs We observe that,  as the disk is geodesically convex by definition},
the billiard map in it is well defined and is a differentiable twist \cite{morais2024twist}. Moreover, as we are assuming that the metrics are ${\mathcal C}^\infty$, the circular billiard maps in our setting are in fact ${\mathcal C}^\infty$.
\notaML{Syok}{integrabilidade}{{\bf Cassio!!!:} dar caracterizacao de totalmente integravel:
orbitas em curvas invariantes rotacionais, folheacao, numero de rotacao, racionais sao ressonantes, trajetorias poligonis de mesmo periometro.

Given an integrable geodesic circle, by definition each billiard orbit lies on an invariant curve wrapping around the cylindrical phase space which is  then foliated by such curves. The points of the  bottom the cylinder are fixed and we can associate to these sets }

It is clear that integrability, like other dynamical characteristics,  is a property that does not depend on the choice of variables that specify the map. 
Our main result states that (total) integrability is not a 
{typical} property among geodesic circles
when considering the set of circles $\mathbf C$, as defined above.
 
{\bf Main Theorem. \label{teo.n.integravel.aberto.denso} }{\em The subset of integrable circles is closed and nowhere dense in the set of circles.}

\section{Density of non integrable circles}
\label{sec:densidade}

\notaIL{Syok}{troquei o disco unitario $U$ por $D$}
We claim that given an arbitrary integrable circle, as defined above, there are non integrable ones  (in the sense that the billiard is not totally integrable) arbitrarily close
to it. 
The strategy of the proof is the same as the one we introduced in \cite{circulo} for the Euclidean circle:
non integrable circles are produced by perturbing the metric of the original integrable circle to break up some rational invariant curve. 
We will show that the construction used in the planar case can be applied to geodesic circles in general, i.e., it works for any original metric. 

\begin{teo}
\label{teo:n.integravel.denso}
The complement of the set of integrable circles is dense in the set of circles $\mathbf C$.
\end{teo}

As we observe in the preceding section (see Theorem~\ref{teo:se.integravel.curvas.racionais.ressonantes} in Appendix~\ref{sec:appb}), a totally integrable twist map has invariant curves of periodic orbits for each rational number in $(0,1)$. This implies that to destroy the integrability of a circle, it is enough to break up  one  of these invariant curves. To simplify our notation we choose the $\frac{1}{3}$ resonant curve which  contains the orbits of period three.

In order to prove our result, given an integrable circle,  we construct a
family of non integrable circles approaching it such that the billiard map in each of these circles has no invariant curve of rotation number $\frac{1}{3}$.
Clearly, by our definition of circle, we are given a metric and define a family of new ones converging to it.

Let $C_0 = C( g_0)$  be an integrable circle. We consider a family of circles $C_\varepsilon = C(g_{\varepsilon} )$ defined by a family of metrics $g_{\varepsilon}  = g_0 + \varepsilon g_1$.
The perturbation $g_1$  will be adjusted to break up the invariant curve of three-periodic orbits,  resulting in non integrable circles for small $\varepsilon \ne 0$.
It will be clear from the argument that the choice of the rotation number $\frac{1}{3}$ is arbitrary and the same construction can be applied to any rational invariant curve with rotation number $\frac{p}{q} \ne \frac{1}{2}$. We point out here that any geodesic circle (integrable or not) is a curve of constant width and so, by Gauss Lemma, all points of the boundary belong to a diameter. Then any circular billiard map %$C(g)$  \in {\mathbf C}$
has an invariant curve of two-periodic orbits which cannot be destroyed while preserving the property that the boundary remains a geodesic circle.

The trajectories associated to the orbits on a rational invariant curve are geodesic polygons, which by the variational principle must have the same perimeter. As in the Euclidean case \cite{circulo}, our construction 
is based on the Melnikov argument, which in the scope of billiards essentially consists of changing the length of some of the original polygonal trajectories. For a complete description and proofs concerning the Melnikov method in the context of billiards  we refer to \cite{ramirez2006break,pinto2013non}. 
To keep the exposition self-contained, we extend the proof from \cite{circulo} to this broader setting to establish 
Theorem~\ref{teo:n.integravel.denso}, addressing the differences from the Euclidean case and filling in key technical details.

%%%%%%%%%%%%%%%%%%%%%%%%%%%%%%%%%
%\ateaqui
%%%%%%%%%%%%%%%%%%%%%%%%%%%%%%%%%%

Before going through the steps of the proof, we observe that we can benefit from the invariance of our geometric objects under coordinate changes to choose a convenient setup:
Let $C(g)$ be and arbitrary circle of radius $R$ and center $c$ in an open set $\mathcal U$ containing the unitary disk $D$,  as in Definition~\ref{def:circle}.
Given a   $\mathcal C^\infty$  diffeomorphism $\varphi: \mathcal U \to \varphi(\mathcal U) \subset \mathbb R^2$  preserving 
the set $D = \{(x,y) \in \mathbb R^2|\, x^2+ y^2 \leq 1\} \subset {\mathcal U}$, the set 
$C( \varphi \! * \! g)$ 
is indeed a circle in the sense that $D$ is a geodesic disk for the metric $\varphi \! *\! g$.
Moreover if  
$\lim\limits_{\varepsilon \to 0} g_{\varepsilon}  = g_0$ 
then $\lim\limits_{\varepsilon \to 0} C(g_\varepsilon) = C(g_0)$ if and only if 
$\lim\limits_{\varepsilon \to 0} C(\varphi \! * \!  g_\varepsilon) =   C_0 (\varphi \! * \! g_0 )$. 
\notaML{Syok}{exponencial}{discutir melhor:
\begin{itemize}
\item em coordenadas exponenciais o centro esta na origem e as retas pelo centro sao retas
\item referencia a $g$ na notacao da exponencial
\end{itemize}
}
{\obs This implies that,
without any loss of generality,
we can assume
that the map { $(x,y) \mapsto \exp_c R\left( x \partial x + y \partial y\right)$},
where $\{ \partial x,\partial y\}$ is a natural basis for the tangent space $T_c  \, \mathcal U$,
is the identity.
 We will say then, that the circle {$C(g)$} is given in exponential coordinates.}

%%%%%%%%%%%%%%%%%%%%%%%%%%%%%

We begin our proof by defining a family of metrics resulting in a family of circles.
\begin{lem}
\label{lem:metricas}
Let $C_0 = C(g_0)$ be a circle of radius $R$ given in exponential coordinates  
and $g_1$  a bilinear form given by
$$g_1 = G(x,y) \bigg(-xy (dx \otimes dy + dy \otimes dx) + x^2 dy \otimes dy +  y^2 dx \otimes dx\bigg)$$
where $\{ dx, dy\}$ is the natural basis of the {\obs cotangent space}.\nota{Syok}{onde?}
If $G$ is a real non negative  $\mathcal C^\infty$ function with {compact} support 
$V \subset {\rm int}(D)$, then for all real number $\varepsilon$ sufficiently small, the set $D$ 
is a geodesic disk for the metric $g_{\varepsilon}  = g_0 + \varepsilon g_1$. 
Moreover, the circles $C_\varepsilon = C(g_{\varepsilon} )$,  have the {\obs same radius} \nota{Syok}{centro?} and a share a common arc-length parametrization of their boundaries.
\end{lem}

\begin{proof} 
{As $g_1$ is a smooth and symmetric bilinear form, $g_{\varepsilon} $ is a smooth metric for small $\varepsilon$.
Using polar coordinates $x = r \cos \theta$ and $y = r \sin \theta$, $g_1$ is rewritten as  
$g_1 = r^4 \, G(r,\theta)  \, d\theta \otimes d\theta$, where $G(r,\theta)$ stands for $G(x=r\cos \theta, y = r\sin \theta)$. 
As $C_0$ is given in exponential coordinates 
the coefficients  of the metrics $g_{\varepsilon} $ are 
$(g_{\varepsilon})_{rr} = R^2$, 
$(g_{\varepsilon})_{r\theta} = 0$ and
{\obs $(g_{\varepsilon})_{\theta\theta}= (g_0)_{\theta \theta} + \varepsilon r^4 G(r,\theta) $}.
\nota{ChGPT}{OK $ (g_0)_{\theta \theta} = R^2 \, r^2$}
Since $(g_{\varepsilon})_{rr}$ is constant and $(g_{\varepsilon}) _{r \theta} $ is zero, the covariant derivative along straight lines through the origin 
$ \nabla_{\partial r} \partial r = 0$ and so
these lines are geodesics. 
It is then easy to verify that the distance of any point of $\partial D$ to the origin is $R$. So, the circles $C_\varepsilon$ have radius $R$ and center at the origin. Moreover, as  the support of $G$ is in the interior of the unit disk $D$, the metrics $g_{\varepsilon}$ coincide with the original metric $g_0$ on the boundary. Consequently the parametrization  of $\partial D$ by arc-lenght is independent of ${\varepsilon}$.}
\end{proof}

%%%%%%%%%%%%%%%%%%%%%%%%%%%%%%%%%%%%%
%%%%%%%%%%%%%%%%%%%%%%%%%%%%%%%%%%%%%%%%%%%%%%%%%%

\begin{proof}[Proof (of Theorem~\ref{teo:n.integravel.denso}).]
%%%%%%%%%%%%%%%%%%%%%%%%%%%%%%
%%%%%%%%%%%%%%%%%%%%%%%%%%%%%%
Let $C_0 = C(g_0)$ be an integrable circle (without any loss of generality, we can assume that $C_0$ is in exponential coordinates) and consider a  family of circles $C_\varepsilon = C(g_{\varepsilon})$ defined by a family of metrics 
$g_{\varepsilon} = g_0 + \varepsilon g_1$, as given in Lemma \ref{lem:metricas},
with $G$ to be specified later. 

To such a family of circles, corresponds a family of circular billiards maps
$T_{\varepsilon}$ of the cylinder $\Omega = {\mathbb S}^1 \times (\minus 1,1)$
generated by the $g_{\varepsilon}$ geodesic distance functions 
$H_\varepsilon (s,\hat s) = {\mathbf d}_\varepsilon(\Gamma(s), \Gamma(\hat s))$.
We take advantage of the fact that here
$\Gamma(s) = (\cos s, \sin s)$  provides a common parametrization of $\partial D$, with  the variable $s \in {\mathbb R}\setminus 2\pi {\mathbb Z} \simeq {\mathbb S}^1$ standing  for the arc-length parameter for  all the circles in the family.

%%%%%%%%%%%%%%%%%%%%%%%%%%%%%%%%%%%%

Since $C_0$ is integrable, there is a unique  rotational curve, invariant by $T_0$, such that every point on it is 3-periodic (see Appendix~\ref{sec:appb} or Proposition~15 and Lemma~16 of \cite{arnaud2009three}). 
The associated trajectories of the points on this $\frac{1}{3}$ resonant invariant curve are geodesic triangles (with respect to the metric $g_0$), which by the variational principle have the same perimeter. So to each $s$ is associated exactly one such triangle, denoted by
$\triangle(s)$, with vertices at
$\Gamma(s)$, $\Gamma(s^+)$ and  $\Gamma(s^-)$. 
Moreover, the invariant curve is the graph of a function $\rho(s)$ which is everywhere differentiable {\obs (Appendix~\ref{sec:appb})} \nota{Syok}{precisa citar?}.
At this point it is worth noting that, in contrast to the Euclidean case, we cannot assume here that the triangles are equilateral, and the invariant curves need not be horizontal lines.

%%%%%%%%%%%%%%%%%%%%%%%%%%%%%%%%%%%

{The second step in our construction is to choose the support of the function $G$ in order to pinch one of these trajectories to break the $\frac{1}{3}$ invariant curve. 
So let us fix an arbitrary  $\tilde s $ and consider the triangle $\triangle(\tilde s )$ of vertices 
$\Gamma(\tilde s )$, $\Gamma( \tilde s^+)$ and $\Gamma(\tilde s^-)$.
Now, let $V \in int(D)$  be a small neighborhood of a point on one of the sides of the triangle, the geodesic segment 
${\Gamma({\tilde s})\Gamma({\tilde s}^+)}$,  as shown on Figure~\ref{fig:circle}.
This will be the compact support of the function $G$.}

\begin{figure}[h]
\begin{center}
\includegraphics[height = 4cm]{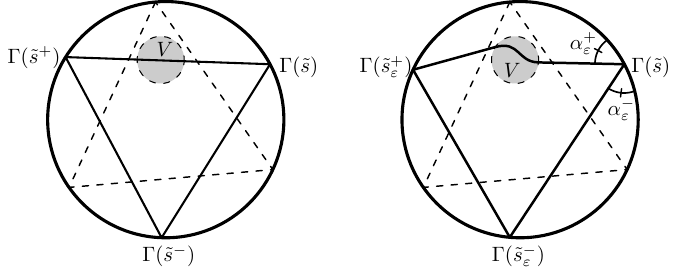}
\end{center}
  \caption{Perturbing the metric inside a circle.}
 \label{fig:circle}
  \end{figure}

%%%%%%%%%%%%%%%%%%%%%%%%%%%%%%%%

\notaML{Syok}{lema2.2}{as hipoteses do Lema 2.2 para existencia das curvas sao:
\begin{itemize}
\item Curva invariante smooth
\item $T_{\varepsilon} = T_0 + O(\varepsilon)$ (como passa da função geradora para o map?)
\end{itemize}
}

{\obs However, 
we observe that, as we cannot assume that the invariant curves of the original billiard $C_0$ are straight horizontal lines, we must rely on the approach in \cite{pinto2013non}.  The discussion of 
the necessary regularity of invariant curves is presented in Appendix~\ref{sec:appb}.

Finally, the technical discussion on the properties of the geodesics related to the change of the metric
is  postponed to Appendix~\ref{sec:distancia}.

For small $\varepsilon$,  the twist property \cite{morais2024twist}
together with the regularity of the $T_0$ invariant curves \cite{sec:appb} allows, as in \cite[Lemma 2.2]{pinto2013non},} the definition
of curves $\rho_{\varepsilon}^+(s)$ and $\rho_{\varepsilon}^-(s)$ such that
$T^3_{\varepsilon}(s,\rho_{\varepsilon}^+(s)) = (s,\rho_{\varepsilon}^-(s))$. The trajectories follow geodesic triangles denoted by  $\triangle_{\varepsilon}(s)$. A trajectory from $\Gamma(s)$ is then three-periodic if and only if 
$\rho_{\varepsilon}^-(s) = \rho_{\varepsilon}^+(s)$
(Figure~\ref{fig:circle}). 
These clearly holds for the triangles not intersecting $V$, the support of the perturbation.

By  \cite[Lemma 2.3]{pinto2013non} we have that
$$
\rho_{\varepsilon}^+(s) - \rho_{\varepsilon}^-(s) = L'_{\varepsilon}(s)
$$
where
$$
 L_{\varepsilon}(s) =
H_{\varepsilon}(s, s_{\varepsilon}^+) 
+ H_{\varepsilon}(s_{\varepsilon}^+,s_{\varepsilon}^-) +H_{\varepsilon}(s_{\varepsilon}^-,s) 
$$
is  the Melnikov's potential, which is the perimeter of the geodesic triangle $\triangle_{\varepsilon}(s)$ whose vertices are $\Gamma(s)$,  $\Gamma(s_{\varepsilon}^+)$ and   $\Gamma(s_{\varepsilon}^-)$. 
{\obs The invariant curve then persists, in the sense that the orbits of its points $(s,\rho^+(s) )$ are three-periodic, if and only the function $L_{\varepsilon}$ is constant, i.e., all the triangles have the same perimeter.} It is clear that the argument of the proof is based on the fact that the localized perturbation affects only certain triangles.

\notaML{ChGPT}{break}{
The statement above
needs either a precise reference or a lemma in the paper.
The authors cite [18], which is appropriate; the Melnikov literature indeed uses nonconstancy of the subharmonic Melnikov potential as a sufficient condition for destruction of the resonant invariant curve.
But it would be better to formulate precisely what "persists" means here: persistence as a rotational invariant graph all of whose points are q-periodic.\\
{\bf Syok: }acho que esta OK
}

%%%%%%%%%%%%%%%%%%%%%%%%%%%%%%%%%%%%%%%%%%%%%%%%
%%%%%%%%%%%%%%%%%%%%%%%%%%%%%%%%%%%%%%%%%%%%%%%%
%%%%%%%%%%%%%%%%%%%%%%%%%%%%%%%%%%%%%%%%%%%%%%%%%

The idea is that in the analysis of the function $L_{\varepsilon}(s)$ we can restrict ourselves  to the first-order terms  in $\varepsilon$. 
As the distance functions are smooth in their variables and  differentiable with respect to the parameter for $\varepsilon = 0$ (Proposition~\ref{prop:derivadadistancia}),
we can write
$$
H_\varepsilon(s, \hat s) = H_0 (s, \hat s) + \varepsilon H_1 (s, \hat s)  + { \ordem(\varepsilon)} 
\quad  \hbox{ with } H_1(s, \hat s) = \left. \frac{\partial}{\partial \varepsilon} H_{\varepsilon} (s,\hat s) \right \vert_{\varepsilon = 0}
$$
\notaML{ChGPT}{uniformidade em $\epsilon$}{Uniformity of the  ${ \ordem (\varepsilon)}$:\\
From the expression bellow  
and $L_1$ non constant, one needs the remainder to be uniform in $s \in S^1$  in order to conclude that  $L_\varepsilon$  is non constant for all sufficiently small $\varepsilon$.
Because $S^1$ is compact this should not be difficult, but it should be stated.
}
It can be proved \cite[Proposition 2.1]{pinto2013non} that
{\obs $$ L_\varepsilon(s) = L_0 + \varepsilon L_1 (s) + { \ordem (\varepsilon)}$$}
where $L_0 =  H_0 (s,s^+) + H_0 (s^+,s^-) + H_0 (s^-,s) $ is the constant perimeter of the original triangles $\triangle (s)$
associated to the points $(s, \rho(s))$  belonging to the $\frac{1}{3}$-invariant curve.
The dependence of the function $L_{\varepsilon}(s)$ on $\varepsilon$ for fixed $s$ is far from being trivial, since besides the geodesics and their length, the vertices of the triangle  themselves depend on $\varepsilon$. 
It turns out that in the computation of $L_1$, the subharmonic Melnikov potential, this last dependence can be disregarded. So we can write
$$
L_1(s) = H_1 (s,s^+) + H_1 (s^+,s^-) + H_1(s^-,s) 
$$
where  $s^+$ and $s^-$  correspond to the vertices of the original triangular trajectory in the unperturbed circle $C_0$ instead of $\triangle_{\varepsilon}(s)$.
Nevertheless, we are  still  left with the dependence of the geodesics and geodesic distances on $\varepsilon$.
This, in fact, is  a key technical point in our construction and will be 
addressed in Appendix~\ref{sec:distancia}.
Explicitly we have that 
$$
L_1 (s) = \left . \frac{\partial}{\partial\varepsilon} \left(
{ \int \sqrt{g_{\varepsilon} (\gamma'_{\varepsilon}(t),\gamma'_{\varepsilon}(t))}} \,dt
\right) \, 
\right \vert_{\varepsilon = 0}
$$
where the integral should be evaluated along the ${\varepsilon}$-geodesic triangle connecting the points of the trajectory corresponding to $s$ in the original integrable circle $C_0$:
$\Gamma(s)$, $\Gamma(s^+)$ and $\Gamma(s^-)$ and $\gamma_{\varepsilon}(t)$ denotes the geodesics of $g_{\varepsilon}$.

\notaML{ChGPT}{suporte}{
Choosing the support V:\\
The sentence bellow
is fine, but the construction should explicitly ensure that there exists a trajectory intersecting V, while there also exists one avoiding V, and preferably that the support does not intersect more than one relevant side of the selected polygon.
This is geometrically obvious in the Euclidean 1/3 case, but the general p/q statement deserves one sentence.
}

As $L_0$ is constant, if $L_1$ is not a constant function, the invariant curve is broken. 
It is clear that $L_1(s)$ is zero for all $s$ such that the associated triangular trajectory does not intersect $V$, the small support of the function $G$. On the other hand,  using the position of $V$ and Proposition~\ref{prop:derivadadistancia}, that gives the derivative of the geodesic distance for $\varepsilon = 0$, we have
$$
L_1({\tilde s}) = 
\left . \frac{\partial}{\partial \varepsilon}
 {\mathbf d}_{\varepsilon} { (\Gamma(\tilde s), \Gamma({\tilde s}^+)) } \right \vert_{\varepsilon = 0}
=  \frac{1}{2} \int \frac{g_1(\gamma'_0 (t),  \gamma'_0 (t) )}{\sqrt{g_0(\gamma'_0 (t),  \gamma'_0 (t) )}} \,dt
=  \frac{1}{2} \int \theta'(t)^2 r(t)^4 G(r(t),\theta(t) ) \, dt
$$
where the integral is taken along the $g_0$-geodesic $\gamma_0$  from { $\Gamma(\tilde s)$ to $\Gamma({\tilde s}^+)$} and $t$ is its 
arc-length parameter.

We now choose a function $G$ which is non negative on its support $V$ and not identically zero on $V \cap \gamma_0$. Moreover, as $\gamma_0$ is not diametrical,  neither $r(t)$ nor $\theta'(t)$ are zero in $V$.
This implies that $L_1(\tilde s) > 0$ (also for $s$ close to $\tilde s$)  and so the $\frac{1}{3}$-invariant curve is broken. 
Hence, for small  $\varepsilon$, the circles $C_{\varepsilon}$ are not integrable, which concludes the proof.
\end{proof}

%%%%%%%%%%%%%%%%%%%%%%%%%%%%%%%%%%%%%%
%\ateaqui
%%%%%%%%%%%%%%%%%%%%%%%%%%%%%%%%%%%%%%%%
%%%%%%%%%%%%%%%%%%%%%%%%%%%%%%%%%%%%%%%%%%%%%
{As a corollary of this proof, the main theorem obtained in \cite{circulo} for the Euclidean case  holds in this broader context, i.e.: Given an integrable geodesic circle $C$ on a surface, and a rational number  $\frac{p}{q} \ne \frac{1}{2} \in (0 , 1)$, it is possible to perturb the metrics inside it in order to destroy the invariant curve of the resulting circular billiard map.}

\begin{prop} \label{prop:quebra}
For any rational number $\frac{p}{q} \ne \frac{1}{2} \in (0 , 1)$ we can define a metric in the unitary disk 
$D = \{(x,y),   x^2+ y^2 \leq 1\} \subset {\mathbb R}^2$
such that its boundary is a geodesic circle and the invariant curve of $\frac{p}{q}$ periodic orbits for the associated billiard map in it is broken, resulting in a circular  billiard which is not totally integrable. \end{prop}

\section{
%Non integrability is an open property 
Integrability is a closed property}

\label{sec:fechado}

{
We turn now to the second part of our main theorem by showing that the subset of integrable circles is indeed closed in the set of all circles.
}

\begin{teo}
\label{teo:fechado}
Let $C_n = C(\mathcal U, g_n) \in \mathcal X$ be a sequence of integrable circles converging to a circle $C= C(\mathcal U, g) \in \mathcal X$. Then  the limit circle $C$ is also integrable. 
%The complement of the set of integrable circles is open in $\mathcal X$.
\end{teo}

%%%%%%%%%%%%%%%%%%%%%%%%%%%%%%%%%%
The main argument in the proof is relatively straightforward, however, it relies on some technical assumptions that we will check later.
It is implicit that integrability concerns the associated billiard maps and that we want to prove that the phase space of  the limit billiard map is foliated by rotational invariant curves.

Even though the dynamical properties of the circular billiards depended only on their geodesics and thus on the metrics, when analyzing the maps, we are faced with the issue of choosing the variables to identify the points on the boundary. This is an inherent nuisance in this description of the dynamics, since its properties obviously cannot depend on the choice of variables.
In the variational approach, the generating function, given by the distance function, is written using arc length.
However, if one uses the canonical variables (arc length and tangential momentum), the domain of the billiard map related to the circle depends on its perimeter (with respect to the metric) and the map on the parametrization itself.
Clearly, a key point to compare the billiard maps is to use the same parametrization of the boundary and so the same variables to identify the point of impact.
In the proof of Theorem~\ref{teo:n.integravel.denso}, we handled this issue by selecting the family of circles so that the metric on the boundary remains unchanged, thereby ensuring a common arc-length parametrization for all circles in the family.
Since in here we are given an arbitrary family or sequence, we cannot assume that this is the case. Nevertheless, we can still choose a common parametrization for all circle to locate a point on the boundary, although for each circle this may not represent the arc length.

%%%%%%%%%%%%%%%%%%%%%%%%%%%%%%%%%%%
\begin{proof}
Let $\Gamma(s)$, for $s \in I =  [0,\ell)  = {\mathbb R} \setminus \ell {\mathbb Z} \simeq {\mathbb S}^1$,
be a parametrization of the unitary circumference $\partial U$ by arc length of the limit circle $C$ and $\Omega =  I  \times (\minus 1,1)$ the phase space of the billiard map $T$, associated to $C$.
We shall prove that, given any point $(s,\rho) \in \Omega$
there exists a rotational curve $\eta$, invariant under $T$
which passes through it.

\notaML{ChatGPT}{phase space}{
{\bf 5.1 The existence of a common phase space needs a more precise conjugacy statement:\\}
The authors correctly point out the problem: canonical coordinates use arc length, and the arc-length parametrization depends on the metric.
They then simply use the same variables $(s,\rho)$ for all $T_n$.
This is plausible, but the argument should explicitly construct the coordinate changes
$(s,\rho) \leftrightarrow (s_n,\rho_n)$
and show that total integrability is preserved under these changes.
In particular, it should be explained whether $\rho$ remains exactly the same geometrical quantity (e.g. tangential component of the unit velocity) under a change of boundary parametrization, or whether a rescaling is involved.
This is important because the invariant curves $\eta_n$ are being compared as subsets of a common cylinder.
}

The billiard maps $T_n$, associated to the circles $C_n$, 
are defined in the same variables $(s, \rho) \in \Omega$ even though in this case  $s$ may not be the arc length for the metrics $g_n$ and $\ell$ may not be the geodesic perimeter of the circles.
By hypothesis, the maps $T_n$ are totally integrable, so  
given a point $(s,\rho) \in \Omega$, 
for each $n$, there  is a rotational curve  $\eta_n$ invariant by $T_n$ containing it. 

Considering the sequence of invariant curves $\eta_n$,
Arzelà--Ascoli Theorem implies the existence of a subsequence converging to a curve $\eta$. 
As the point  $(s,\rho)$ belongs to all the curves of the subsequence, it is clear that it must belong to the limit $\eta$.

To conclude the argument, it remains to show that the curve $\eta$ is invariant by $T$. Let us consider an arbitrary point $(s_0,\rho_0)$ on it. 
We can chose an integer $n$ and a point  $(s_0,\rho^n_0) \in \eta_n$ such that $T_n (s_0,\rho^n_0) \in \eta_n$ is arbitrarily close to the curve $\eta$. On the other hand, as the maps are continuous and assuming that they converge 
to $T$, we have that  
$T(s_0,\rho_0)$  is arbitrarily close to
$ T_n (s_0,\rho^n_0)$.
\end{proof}

\notaML{ChatGPT}{item2}{
{\bf 2. The $C^2$ topology versus the regularity actually needed:}

This is probably the most technical point in the paper. The authors define their topology using the $C^2$ convergence of the metrics, and then need the convergence of the billiard maps and, crucially, of their derivatives. In Proposition 3.2 (na versao 4.0) they claim:
$$
T_{\epsilon} \to T_0 \hbox{ and }  DT_{\epsilon} \to DT_0 
$$
The argument uses the second derivatives of the generating function $H_{\epsilon}$ which in turn come from the second derivative of the distance function.The paper needs to be much more explicit about {\bf what regularity of the metric is required to obtain $C^2$  regularity of the boundary distance function.}
At the present  there is a potential mismach:
\begin{itemize}
\item the metrics are $C^{\infty}$
\item the topology is obly $C^2$
\item the billiard map requires second derivatives of the generating function
\item those second derivatives depend on the Jacobi-field/geodesic informations
\end{itemize}
The authors need a precise statement of the form:

\centerline{\em If $g_n \to g$ in $C^2$ then $H_n \to H$ in $C^2$ on the relevant compact set $\partial D \times \partial D$ away from the diagonal}

If that  is the correct statement it should be proved carefully in Appendix A or quoted from an appropriate source.

At present Appendix A proves only that the variation of the distance with respect to a parameter under firly strong smoothness assumptions. Proposition A.2 is stated in terms of the continuity of the geodesics, while Proposition A.3 gives the first derivative of the distance with respoect to $\epsilon$. That is not obviously enough for the $C^2$ convergence needed later

}

%%%%%%%%%%%%%%%%%%%%%%%%%%%%%%%%%%

In what follows we will fulfill the technical aspects in the proof of the Theorem: at first, 
we will prove 
the convergence of the billiard maps
and finally 
verify that the conditions to apply the Arzelà--Ascoli Theorem hold. 

%%%%%%%%%%%%%%%%%%%%%%%%%%%%%%%%%%%
To establish the convergence 
of the billiard maps $T_n \to T$ and their derivatives $DT_n \to DT$, we rely on the convergence of the associated generating functions, namely the distance functions. For this purpose, we use the results in Appendix~\ref{sec:distancia}, which concern the continuity of these objects within a family of metrics.

\begin{prop}{\bf (Proposicao 3.4 na versao completa 4.0 enviada ao ChatGPT)}
\label{prop:map-converge} 
Let $C_\varepsilon = C(g_{\varepsilon})$ be a family of circles
given by a continuous  and differentiable one  parameter family of  metrics $g_{\varepsilon}$ on the unitary disk $U$.
Let $\Gamma(s)$ be a parametrization of $\partial U$ such that the parameter $s$ is the arc length of $C_0$. 
The associated billiard maps $T_{\varepsilon} : \Omega \to \Omega$ are expressed in the variables $(s, \rho)$.
Then, for each $s \in I = [0,\ell)$ and $\rho \neq \pm 1$
$$\lim_{\varepsilon \to 0} T_{\varepsilon}(s, \rho) =  T_0(s,\rho)
\hbox{ and }
\lim_{\varepsilon \to 0} DT_{\varepsilon}(s, \rho) =  DT_0(s,\rho)
$$
\end{prop}

%%%%%%%%%%%%%%%%%%%%%%%%%%%%%%%%%%%%%%%%%%%%%%%%%%%%
%%%%%%%%%%%%%%%%%%%%%%%%%%%%%%%%%%%%%%%%%%%%%%%%%%%%%%%%
\begin{proof}
By the twist property  \cite{morais2024twist}, 
the billiard map in a circle $C_{\varepsilon}$, in its canonical variables,
is generated by the distance function. 
The point is that the arc-length parametrization depends on $\varepsilon$ through
\begin{equation}
s_{\varepsilon}(s) =  \int_0^s \sqrt{g_{\varepsilon}\left(\Gamma'(s), \Gamma'(s)\right)}\, ds
\label{eq:def.comprimento.arco}
\end{equation}
Here, by hypothesis, 
$s$ is the arc length parameter of the circle $C_0$ and $\Gamma$ is the corresponding parametrization of the boundary $\partial U$.
As we assume the metric to be smooth, it is clear that the arc length $s_{\varepsilon}$ is a ${\mathcal C}^{\infty}$ function converging to the identity as $\varepsilon$ goes to zero.

Using the common parametrization of the boundary, 
the distance function is given by $H_{\varepsilon}(s,\hat s) =   {\rm d}_{\varepsilon}(\Gamma(s),\Gamma(\hat s))$ and the generating equations of the map $T_{\varepsilon}$, translated to the common variables  $(s,\rho) \in \Omega$, are
\begin{eqnarray}
\rho &= -&\partial_1 H_{\varepsilon} (s,\hat s) \, \frac{1}{s'_\varepsilon(s)}
 \label{eqn:map}\\
\hat \rho &= &\partial_2 H_{\varepsilon} (s,\hat s)  \, \frac{1}{s'_\varepsilon(\hat s)} \nonumber
\end{eqnarray}
These equations implicitly define the billiard map 
$$
(\hat s, \hat \rho) = (S_{\varepsilon}(s,\rho) , P_{\varepsilon}(s, \rho)) = T_{\varepsilon}(s,\rho) 
$$
%which is ${\mathcal C}^{k-1}$ if the boundary given by $\Gamma$ is ${\mathcal C}^{k}$. 
Proposition~\ref{prop:geodesicas.variam.suavemente} in Appendix~\ref{sec:distancia} asserts that, as  $\varepsilon \to 0$, the distance functions ${\rm d}_\varepsilon$ converge to ${\rm d}_0$. % together with their derivatives.
Consequently
$
H_\varepsilon(s, \hat s) \to H_0(s,\hat s)
$.
Since the proposition also establishes the convergence of the derivatives of the distance functions, we obtain
$$
\partial_1 H_{\varepsilon} (s,\hat s) \to \partial_1 H_0 (s,\hat s) \, , \,
\partial_2 H_{\varepsilon} (s,\hat s) \to \partial_2 H_0 (s,\hat s) 
$$
Moreover, as $s'_{\varepsilon}(s) \to 1$ as $\varepsilon \to 0$, equations \ref{eqn:map}  imply the convergence of the billiard maps
$$ S_{\varepsilon} \to S_0 \, ,  \, P_\varepsilon \to P_0 \qquad \hbox{ i.e. } \qquad
T_{\varepsilon}(s,\rho) \to T_0(s, \rho)$$
Finally, as the tangent maps $DT_{\varepsilon}$ are given --implicitly-- in terms of the second derivatives $\partial_{ij} H_{\varepsilon}$ \cite{gole2001symplectic,tabachnikov2005geometry} which  converge to the corresponding $\partial_{ij} H_0$ also by Proposition~\ref{prop:geodesicas.variam.suavemente}, we conclude that
$$
 DT_\varepsilon(s, \rho) \to DT_0(s, \rho)
$$

\end{proof}

%%%%%%%%%%%%%%%%%%%%%%%%%%%%%%%%%%%%%%%%%%%%%%%%%%%%%%%%
Translating this result into the context of discrete sequences we have: 
$$
\hbox{If  $s \in I$ and $\rho \neq \pm 1$,
then
     $\displaystyle \lim_{n \to \infty} T_{n}(s, \rho) =  T(s,\rho)$  
and 
$\displaystyle \lim_{n \to \infty} DT_{n}(s, \rho) =  DT(s,\rho)$.}
$$
%%%%%%%%%%%%%%%%%%%%%%%%%%%%%%%%%%
%%%%%%%%%%%%%%%%%%%%%%%%%%%%%%%%%%%%%%%%%%%%%%%%%

%%%%%%%%%%%%%%%%%%%%%%%%%%%%%%%%%%%%%%%
Before going to the last step of the proof of Theorem~\ref{teo:fechado}, we observe that
it was proven in Theorem~5 of \cite{morais2024twist} that  Mather's Theorem only holds on non negative curvature surfaces under some restrictive conditions. 
Consequently, on general surfaces, convex billiards with a point of zero geodesic curvature may have rotational invariant curves.  
However, it follows from the proof of this theorem that these invariant curves cannot be arbitrarily close to the boundary.
In particular, this implies that zero geodesic curvature prevents (total) integrability. 

\begin{lem}\label{lem:curvatura zero}
Let $C_n = C(\mathcal U, g_n) $ be sequence of integrable circles converging to a circle $C= C(\mathcal U, g)$. 
Then  the boundary of $C$ has strictly positive geodesic curvature.
\end{lem}
\begin{proof}
As we assume that the circles in the sequence are integrable, they do not have points of zero geodesic curvature. 
Let us suppose that a sequence of integrable circles converges to a circle $C$ with a point of zero geodesic curvature.  So there exists an open set containing the boundary of the phase space of the billiard map $T$ associated to $C$ with no invariant curves. 
By Birkhoff's Theorem, this set must contain hyperbolic periodic points.
Therefore, any twist map close to $T$ also possesses hyperbolic periodic points which contradicts the fact that the maps of the sequence are integrable. We conclude that the limit of a sequence of integrable circles has strictly positive geodesic curvature.
\end{proof}

%%%%%%%%%%%%%%%%%%%%%%%%%%%%%%%%%%%%%%%%%%%%%%%%
\notaML{ChatGPT}{6}{
{\bf 6. Proposition 3.4 does not yet give the uniform convergence used in Lemma 3.6 }\\
This is a major technical gap.
Proposition 3.4 is stated only for $\rho \ne \pm 1$. But Lemma 3.6 subsequentely says that this yelds uniform convergence on 
$I \times [-1,1]$. That does not follows from the proposition as currently stated.

The boundary $\rho = \pm 1$ is precisely where the billiard map becomes singular in the usual canonical coordinates, so this is not something I would leave implicit.
The authors need one of the following:
\begin{enumerate}
\item prove uniform extension of the relevant derivatives to the boundary;
\item prove a separate boundary asymptotic estimate and combine it with interior convergence;
\item formulate Lemma 3.6 only on $I \times [-1+ \delta, 1-\delta]$, and then explain how this is sufficient.
\end{enumerate}
As written, the argument jumps from pointwise convergence away from the boundary to uniform convergence on the closed phase space.
}

\notaML{ChatGPT}{7}{
{\bf 7. The uniform Lipschitz bound in Lemma 3.6 requires more detail}\\
The authors write:
"So each $T_n$ is a uniform twist. Birkhoff's Theorem then implies that the invariant curves of $T_n$ are Lipschitz functions with a constant $K$ which works for all the curves."
This is plausible, but the precise dependence of the Lipschitz constant needs to be stated.
A Birkhoff graph theorem gives a graph property and Lipschitz estimates under quantitative twist hypotheses, but one should identify the quantities entering the estimate and verify that they are uniformly bounded in n.
At present the manuscript essentially argues
$\partial_{\rho} S_n >c>0$ implies uniform Lipschitz bound.
That implication is too compressed.
This is especially relevant because this uniform Lipschitz bound is the key compactness input for the entire proof of closedness.
}

\notaML{ChatGPT}{8}{
{\bf 8. Lemma 3.5 needs to be rewritten more rigorously}\\
The argument is:
\begin{itemize}
\item if the limiting boundary has zero geodesic curvature somewhere,
\item then there is a neighborhood of the boundary with no invariant curves,
\item Birkhoff's theorem gives hyperbolic periodic points,
\item these persist under perturbation,
\item contradiction with total integrability.
\end{itemize}
The basic idea is sound, and it is connected to the authors' previous work on billiards on general surfaces. That previous paper indeed establishes restrictions on invariant curves depending on the geometry of the boundary.
However, the current proof needs to specify precisely which result from [paper1] is being used.
In particular:
\begin{enumerate}
\item
What exactly is the statement of [paper1, Theorem 5] being invoked?
\item
Does it really imply an open annular neighborhood of the entire boundary phase-space component containing no invariant curves?
\item
Why must that region contain a hyperbolic periodic orbit?
\item
What topology is being used to assert persistence of the hyperbolic orbit?
\end{enumerate}
These are standard dynamical-systems arguments, but since Lemma 3.5 is essential for the uniform twist estimate, I think they need to be written down.
}

To complete the proof, we will show that the conditions to apply the Arzelà--Ascoli Theorem hold.

\begin{lem}{\bf (Lemma 3.6 na versao completa 4.0)}
Let $T_n$ be a convergent sequence of integrable circular billiards and, for a given point $(s,\rho) \in \Omega$, let $\eta_n$ be the correspondent invariant curves through it. 
Then the {sequence} 
 of curves $\eta_n$ is bounded and equicontinous.
\end{lem}
\begin{proof}
According to Definition~\ref{def:converg-circ}, the convergence of the circles $C_n$ is in fact the ${\mathscr C}^{2}$ convergence of the  ${\mathscr C}^{\infty}$ metrics $g_n$. 
So, as the metrics $g_n \to g$, the geodesic curvatures $\kappa_n(s) \to \kappa(s)$ uniformly in the compact set $I$. 
This implies that at least for $n$ large enough the positive geodesic curvatures are bounded away from zero by a constant which    does not depend on $n$.
%%%%%%%%%%%%%%%%%%%%%%%%%%%%%%%%%%%%%%%%%%
Let $S_n$ and $S$ denote the first coordinate of the maps $T_n$ and $T$, respectively.
Using the asymptotic formula of the billiard map for small angles given by  Proposition~3.4 of \cite{morais2024twist}
we have that $\frac{\partial S_n}{\partial \rho }(s,\pm 1) \to \frac{\partial S}{\partial \rho} (s, \pm 1) > 0$ since
$k_n(s)$ remains positive for large $n$.
%%%%%%%%%%%%%%%%%%%%%%%%%%%%%%%%%%%
Together with Proposition~\ref{prop:map-converge}
this gives the uniform convergence of the derivative 
$\frac{\partial S_n}{\partial \rho }(s,\rho) $
in the compact set 
$I\times[\minus 1,1]$. 
%%%%%%%%%%%%%%%%%%%%%%%%%%%%%%%
{
So each  $T_n$ is a uniform twist. Birkhoff's Theorem then implies that the invariant curves of  $T_n$ are 
Lipschitz functions with a constant $K$ which works for all the curves. 
Moreover, as the bounds on $\frac{\partial S_n}{\partial \rho }(s,\rho) $
do not depend on $n$, the Lipschitz constant $K$ also does not depend on $n$.
Now, let $(s,\rho) \in I \times (\minus 1,1)$, and let $\eta_n$ be the curve  invariant under $ T_n$ that contains this point. 
Each $\eta_n$ is the graph of a Lipschitz function with constant $K$. 
Hence, the the sequence $\eta_n$ is equicontinuous and bounded.
}
\end{proof}

\begin{comment}
{\bf Proposition 3.4 \cite{morais2024twist}} {\em
%\label{prop:aproximacaoassintotica}
Let $\gamma$ be an oval on a surface.
%{\obs Let $\gamma$ be a $\mathscr C^2$ closed curve in a totally normal neighborhood and with geodesic curvature $\kappa > 0$. }
The associated billiard map  $T(s_1,\theta_1) = (s_2, \theta_2)$ satisfies
\begin{equation} \left\{ \begin{array}{l}
 s_2 =  s_1 + \dfrac{2 \theta_1}{\kappa(s_1)} + o\left(  \theta_1\right) \\[2ex]
 \theta_2 = \theta_1 + o\left(  \theta_1 \right) 
\end{array} \right.
\label{eq:aproximacaoassintotica}
\end{equation}
where $\ordem(x)$ denotes a function such that $\displaystyle \lim_{x \to 0} \dfrac{o(x)}{x} = 0$.
}
\end{comment}
%%%%%%%%%%%%%%%%%%%%%%%%%%%%%%%%%%%%%%%%%%%%%
This concludes the steps in the proof of Theorem~\ref{teo:fechado} and so of our Main Theorem.

\appendix
%% Derivada da distância em qualquer métrica.

\newcommand{\y}{{\bar{\tt x}} }

\section{Some basic facts on geodesics and geodesic distances associated to a family of metrics}
\label{sec:distancia}

We consider an open set in $\mathbb R^2$ equipped with a family of metrics $g_\varepsilon$ and investigate how geodesics and geodesic distances vary as the metric slightly changes from  $g_0$.
In particular, to establish our main results, we need to compute the derivative of the geodesic distance with respect to $ \varepsilon$.  
However, to control this derivative, one has to control the geodesic itself. 
Even though, as an initial value problem,  the geodesics  vary smoothly with the metrics, when it comes to the distance between two given points, one has to deal with a boundary  problem. 
In this case, a crucial point  is the uniqueness of geodesics for the metric $g_0$.
Under more general conditions, the derivative of the distance function may not even exist. 
To avoid such problems,
%in the definition of  the perturbation of the geodesics under small changes of the metric}
we require our basic objects to satisfy certain properties, which are assumed throughout this work.

%%%%%%%%%%%%%%%%%%%%%%%%%%%%%%%
\begin{comment}
{reescrever o exemplo mais informalmente, evitando introduzir notacao ($\ell, {\rm d}, \gamma$).
quem sao x e y? mudar notacao de pontos}
{\obs The example bellow highlights this point.

\begin{obser}
\label{rmk:exemplocirculo}
Let us consider $\mathbb S^1 = \{\exp(i t) \in \mathbb C;\, t \in [0, 2 \pi)\}$ equipped with $g_\varepsilon (p)( v, v) = (1 + \varepsilon f(p))^2$, where $p = \exp(i\theta) \in \mathbb S^1$ and $v = \exp(-i \theta) \in T_p\mathbb S^1$. We choose $f: \mathbb S^1 \to [0, +\infty)$ such that $f(\exp(i t)) = 0 $ for $t \in [0,\pi]$ and $ \displaystyle \int_\pi^{2\pi} f( \exp(it)) dt  = 1$. 

There exists only 2 paths contained in $\mathbb S^1$ from {\att $x=1 $ to $y = -1$}. These curves can be parametrized by  $\gamma_1(t) = \exp(it)$ and $\gamma_2(t) = \exp(-it)$ for $t \in [0, \pi]$. Their lengths $\ell_\varepsilon$ with respect the metric $g_\varepsilon$ are $\ell_\varepsilon(\gamma_1) = \pi$ and $\ell_\varepsilon(\gamma_2) = \pi + \varepsilon$. Hence, {\att ${\rm d}_\varepsilon(x,y) = \pi$ if $\varepsilon \geq 0$ and ${\rm d}_\varepsilon(x,y) =\pi+\varepsilon$ otherwise}. In this case ${\rm d}_\varepsilon$ is not differentiable at $\varepsilon =0$.
%A frase seguinte está errada, quis dizer que V(\varepsilon, s) pode não ser continua
%In fact $\gamma_\varepsilon$ may be chosen so it is not even continuous.
\end{obser}
}
\end{comment}
%%%%%%%%%%%%%%%%%%%%%%

\begin{assu}\label{defi:basico}
$\mathcal U \subset \mathbb R^2$ is an open set with a one parameter family $g_\varepsilon$ of  $\mathscr C^\infty$ metrics. The metrics and their derivatives  are continuous in $\mathcal U$
with respect to the parameter $\varepsilon$.
Moreover,  $\mathcal U$ is a totally normal set for the metric $g_0$.
$U \subset \mathcal U$ is  a compact $g_0$-geodesically convex set with a smooth boundary. 
\end{assu}

Convexity here is {\it strict}: for any two points $\x,\y \subset U$ there is a unique geodesic from $\x$ to $\y $ contained in $ {\rm int}(U) \cup \{\x, \y \}$. 
In other words, $\partial U$ does not contain geodesic segments. 
The aforementioned properties of the family of metrics imply that this is also true for small $\varepsilon$. 
Moreover, the $g_{\varepsilon}$ geodesics are close to the original $g_0$ ones. 
This is the statement of  Proposition~\ref{prop:geodesicas.variam.suavemente} bellow.
%Each metric induces a distance ${\rm d}_\varepsilon(x,y) = \ell_\varepsilon(\gamma_\varepsilon)$, where $\ell_\varepsilon$ is the length of a curve in the metric $g_\varepsilon$. 

\begin{prop}
\label{prop:geodesicas.variam.suavemente}
Let $\x ,\y \in U$ be fixed. For small $\varepsilon$, $U$ is also geodesically convex with respect to the metric 
$g_\varepsilon$. 
Moreover, if $\gamma_\varepsilon: [0,1] \to U$ is the unique geodesic  for $g_\varepsilon$ such that $\gamma_\varepsilon(0) = \x$ and $\gamma_\varepsilon(1) = \y$,
then $ \gamma_\varepsilon(s)$ and its derivatives with respect to $s$ are continuous in $\varepsilon$. 
In particular, 
{$\displaystyle\lim_{\varepsilon \to 0} \gamma_\varepsilon(s) = \gamma_0(s)$ and}
$\displaystyle\lim_{\varepsilon \to 0} \gamma_\varepsilon'(s) = \gamma_0'(s)$.
\end{prop}

\begin{proof}
The geodesic field induced by $g_\varepsilon$ in the tangent bundle $T\mathcal U$ is continuous with respect to the parameter 
$\varepsilon$ and $\mathscr C^{\infty}$ with respect to the initial conditions $(p,v) \in T\mathcal U$. 
Its flow $\varphi_\varepsilon(t, (p, v))$ retains the same class of differentiability for $\varepsilon$ and for $(p,v)$ and  is 
$\mathscr C^\infty$ in the variable $t$. 
The same differentiability properties apply to the exponential map defined by
$\exp^\varepsilon (p,v) = \exp^\varepsilon_p v = \pi \circ \varphi_\varepsilon (1, (p,v))$, 
where $\pi : T\mathcal U \to \mathcal U$ is the canonical projection.
As $U$ is compact, we can, reducing $\mathcal U$ if necessary, assume that $\mathcal U$ is a totally normal set for all $g_\varepsilon$.

 Let $\{ w_1, w_2\}$ be an orthonormal basis of $T_{\x} \mathcal U$ (with respect to $g_0$) and define $v_\theta  = w_1 \cos \theta + w_2 \sin \theta \in T_{\x}U$. 
We then define the function  $f(\varepsilon, \theta, t) = \exp^\varepsilon_{\x} t v_\theta$ and note that $f(0,\theta_0, t_0) = \y$ for some $\theta_0, t_0$, with $t_0>0$. 
We will use a version of the Implicit Function Theorem for continuous functions, since we cannot assume a priori that $f$ is differentiable with respect to  $\varepsilon$
(see, for instance, Theorem 4.1 and Corollary 4.2 of  \cite{biasi2008implicit}). 
The required hypotheses hold here as
$$\left\{
\begin{array}{l}
     \dfrac{\partial f}{\partial \theta}   (\varepsilon, \theta, t) = (d\exp^{\varepsilon}_{\x} )_{t v_\theta} \cdot t \dfrac {\partial v_\theta}{\partial \theta}   \\[1.5ex]
     \dfrac{\partial f}{\partial t}  (\varepsilon, \theta, t) = (d\exp^{\varepsilon}_{\x} )_{t v_\theta} \cdot v_\theta
\end{array}\right.$$
are linearly  independent for $t \neq 0$,
implying the existence  of continuous functions $\theta(\varepsilon)$ and $t(\varepsilon)$ 
such that  $f(\varepsilon, \theta(\varepsilon), t(\varepsilon)) = \y$. 
So, for each $\varepsilon$ sufficiently small  the unique geodesic from $\x$ to $\y$ is given by $V(\varepsilon,s) = f(\varepsilon, \theta(\varepsilon), s t(\varepsilon))$ and the claimed differentiability follows.

To establish the convexity of $U$, note that our previous results imply that for any $\x,\y \in U$ there exists an $\varepsilon_0>0$ such that for $|\varepsilon|<\varepsilon_0$, we have $\gamma_\varepsilon \in U$.
Although  the constant $\varepsilon_0$ depends on the specific points $\x$ and $\y$, a continuity argument shows that the same $\varepsilon_0$ applies to points close to $\x$ and $\y$. By compactness, we conclude that $U$ is geodesically convex for $g_\varepsilon$ with sufficiently small $\varepsilon$.
\end{proof}

%%%%%%%%%%%%%%%%%%%%%%%%%%%%%%%%%%%%%%%%%%%%%%%%%%%%

We now turn our attention to the geodesic distances induced by the metrics. 
Assuming the properties in definition~\ref{defi:basico} the family of metrics can be written as 
$g_{\varepsilon} = g_0 + \varepsilon g_1 +\ordem(\varepsilon) $.

Let $\ell_\varepsilon(\alpha)$ denote the length of a curve $\alpha:[0,1] \to \mathcal U$ with respect to a metric $g_{\varepsilon}$. Its Taylor expansion as a function of $\varepsilon$ can be written as
\begin{equation} \label{eqn:taylorcomprimento}
\ell_\varepsilon(\alpha) = \int_0^1 \sqrt{ g_{\varepsilon}(\alpha',\alpha') }ds = 
\ell_0 (\alpha) +  \frac{\varepsilon}{2}  \int_0^1 \ \frac{g_1(\alpha',\alpha')}{\sqrt{g_0 (\alpha',\alpha')}}ds +
\ordem(\varepsilon)
\end{equation}
where $\alpha'$ stands for $\alpha'(s)$.  

The induced geodesic distance between two given points is 
$$ {\rm d}_\varepsilon (\x,\y) = \ell_\varepsilon (\gamma_\varepsilon)$$
 where $\gamma_\varepsilon$ is the geodesic connecting them. So  ${\rm d}_\varepsilon (\x,\y)$ may be given by  
expression~\ref{eqn:taylorcomprimento} above upon replacing $\alpha$ by $\gamma_\varepsilon$. 
However, to obtain the Taylor expansion of $ {\rm d}_\varepsilon (\x,\y)$ one has to deal with the dependence on 
$\varepsilon$ of the geodesic curve itself. 

\begin{prop} Let $\x,\y \in U$ be arbitrary given points, ${\rm d}_\varepsilon$ the induced  distance and $\gamma_0:[0,1] \to U$ the geodesic from $\x$ to $\y$ for $g_0$. 
If $g_\varepsilon$ is continuously differentiable with respect to $\varepsilon$ then
$$\dfrac{d}{d\varepsilon} \Bigg|_{\varepsilon = 0}  {\rm d}_\varepsilon(\x,\y) = \dfrac{1}{2} \int_0^1 \dfrac{g_1( \gamma_0'(s), \gamma_0'(s))}{\sqrt{g_0 (\gamma_0'(s), \gamma_0'(s))}} ds$$
 where $g_\varepsilon = g_0 + \varepsilon g_1 + \ordem(\varepsilon)$.
	\label{prop:derivadadistancia}
\end{prop}

\begin{proof}%[Proof (of Proposition \ref{prop:derivadadistancia})]
We need compute the first order in $\varepsilon$ term of
$$
{{\rm d}_\varepsilon(\x,\y) - {\rm d}_0(\x,\y)}
=
 \ell_\varepsilon(\gamma_{\varepsilon})  
- 
 \ell_0(\gamma_{0}) 
=
\left( \ell_\varepsilon(\gamma_{\varepsilon}) - \ell_0(\gamma_{\varepsilon}) \right) 
- 
\left( \ell_0(\gamma_{\varepsilon}) - \ell_0(\gamma_{0}) \right)
$$
Using  equation~\ref{eqn:taylorcomprimento} we can write
$$
		\ell_\varepsilon(\gamma_\varepsilon)  =  \ell_0(\gamma_\varepsilon) + \int_0^1 \dfrac{\varepsilon}{2} \dfrac{ g_1(\gamma_\varepsilon',\gamma_\varepsilon')}{\sqrt{ g_0(\gamma_\varepsilon',\gamma_\varepsilon')}} ds + \ordem(\varepsilon) 
$$
We observe that in equation~$\ref{eqn:taylorcomprimento}$ the function $\ordem(\varepsilon)$ depends on the first derivative of a fixed curve
$\alpha$ and then $\displaystyle \lim_{\varepsilon\to 0} \dfrac{\ordem(\varepsilon)}{\varepsilon} = 0$. 
By Proposition~\ref{prop:geodesicas.variam.suavemente} we have that $\gamma_\varepsilon' \to \gamma_0'$ and this implies that $\dfrac{\ordem(\varepsilon)}{\varepsilon} \to 0$ still holds. So, we can conclude that 
\begin{equation}
		\lim_{\varepsilon \to 0} \dfrac{d_\varepsilon(\x,\y) - \ell_0(\gamma_\varepsilon)}{\varepsilon} = \dfrac 12 \int_0^1 \dfrac{g_1(\gamma_0',\gamma_0')}{\sqrt{g_0(\gamma_0', \gamma_0')}} ds
		\label{eq:derivada.dist.lim1} 
	\end{equation}
On other hand, again by Proposition \ref{prop:geodesicas.variam.suavemente} we can use the first variation formula to  get
\begin{equation}
		\lim_{\varepsilon \to 0} \dfrac{d_0(\x,\y) - \ell_0(\gamma_\varepsilon)}{\varepsilon} = 0
		\label{eq:derivada.dist.lim2} 
	\end{equation}
The previous limit expresses the fact that $\gamma_0$ is a critical point of $\ell_0$,
since $\gamma_0$ is a minimizing geodesic for $g_0$.  Combining equations \eqref{eq:derivada.dist.lim1} and \eqref{eq:derivada.dist.lim2} we obtain
 $$ 
\dfrac{d}{d\varepsilon} \Bigg|_{\varepsilon = 0} d_\varepsilon(\x,\y) 
= \lim_{\varepsilon \to 0} \dfrac{d_\varepsilon(\x,\y) - d_0(\x,\y)}{\varepsilon} = \dfrac 12 \int_0^1 \dfrac{g_1(\gamma_0'(s), \gamma_0'(s))}{\sqrt{g_0(\gamma_0'(s), \gamma_0'(s))}} ds $$
\end{proof}

\section{On the properties of rational invariant curves of totally integrable twist maps}
%{Toda curva invariante ressonante é suave}
\label{sec:appb}

The purpose of this appendix is to prove some properties of invariant curves of integrable twist maps we used in this work: {\em Every rotational invariant curve with rational rotation number is resonant. Furthermore, if the map is of class $\mathscr C^{k}$, then such curve is also of class $\mathscr C^{k}$}. 
These results, in a more general context, can be found in \cite{arnaud2009three}.
% and are generally regarded as standard in the area. 
For completeness of this work, we provide here direct proofs of the properties we need. This appendix is self-contained and may be read independently. For definitions and properties of twist maps in general, we refer to \cite{birkhoffDynSys,herman1983,lecalvez1990,lecalvez1991,ragazzo,gole2001symplectic} and to \cite{meiss, mather1994,bangert} for more a especific discussion on invariant sets. 

Let $T: (s,\rho) \mapsto (S(s,\rho),P(s,\rho))$ be a 
{positive} ($\frac{\partial S}{\partial \rho} > 0$)
 twist map of class $\mathscr C^{k}$, $k \ge 1$, defined on
the cylinder  $\Omega = \mathbb S^{1} \times [\minus 1,1]$ and preserving both area and orientation.
An invariant curve is called rotational if it is homotopically non-trivial. 
It is a $T$-invariant essential
 simple closed curve in $\Omega$. By Birkhoff's Theorem a rotational invariant curve is the graph of a Lipschitz function
 $\rho : \mathbb S^{1} \to [\minus 1,1]$. It is therefore a set
$$
\eta = \graf(\rho) = \{ (s, \rho(s)) \in \Omega : s \in \mathbb S^{1} \}
$$
that satisfies $T(\eta) = \eta$. 
The restriction of $T$ to $\eta$ induces a map 
which also
by Birkhoff's Theorem,  is an orientation preserving  circle homeomorphism and its rotation number is the rotation number of the curve  $\eta$. If this rotation number is rational we say that $\eta$ is a rational invariant curve. 
Since we are concerned only with rotational invariant curves, we will henceforth omit the adjective rotational.
Therefore it is understood that the term invariant curve always refers to a rotational invariant curve.

The  lift of $T$  to  $\mathbb R \times [\minus 1,1] $ will be denoted by $\widetilde T$. The map $\Pi$
denotes the projection onto the first (either in $\mathbb S^{1}$ or $\mathbb R$) coordinate.
We assume that the boundary components of $\Omega$, namely $\mathbb S^{1} \times \{\minus 1\}$ and $\mathbb S^{1} \times \{1\}$, are invariant curves formed by fixed points and that their rotation numbers are $0$ and $1$. So we choose the lift such that $\widetilde{T}(s,\minus 1) = (s, \minus1)$ and $\widetilde{T}(s,1) = (s+1,1)$. 

\begin{obser}\label{obs:disjuntas}
Two invariant curves with distinct rotation numbers are necessarily disjoint. 
Moreover, the curve with the larger rotation number lies above the one with the smaller rotation number.
Suppose now that $\eta =  \graf(\rho) $ and $\hat \eta =  \graf(\hat \rho)$ are invariant curves with the same rotation number. 
Let $\omega$ and $\hat \omega$ be the region under $\eta$ and $\hat \eta$ respectively. 
The region $\omega \cup \hat \omega$ is invariant and so its upper boundary defined by
 $\max \{\rho(s) ,\hat \rho(s) \}$ is an invariant curve. The same is true for $\min \{\rho(s) ,\hat \rho(s) \}$, as $\omega \cap \hat \omega$ is also an invariant region. 
Having said that, given two arbitrary invariant curves defined by $\rho$ and $\hat \rho$ such that $\rho(s_0) < \hat \rho(s_0)$ for some $s_0$, 
we may always assume that 
$\rho(s) \le \hat \rho(s)$ for every $s$.
\end{obser}

A twist map is said to be {\em totally integrable} if every point  lies on a rotational invariant curve. 
Alternatively total integrability can defined by the existence of a foliation of the phase space by invariant curves. 
\cite{arnaud2009three,arnaud2023weak}

%%%%%%%%%%%%%%%%%%%%%%%%%%%%%%%%%%%%%%%%%%%%%%
%%%%%%%%%%%%%%%%%%%%%%%%%%%%%%%%%%%%%%%%%%%%%%%%%%
Recall  that $T$ is a positive twist if, for every $s$, the inequality $\rho < \hat \rho$ implies $S(s,\rho) < S(s,\hat \rho))$, that is, the map $T$ shifts vertical lines to the right (in the lift).
Now, if $T$ is totally integrable, its iterates also have the twist property. 

%%%%%%%%%%%%%%%%%%%%%%%%%%%%%%%%%%%%%%%%%%%%%%%%%%%
\begin{lem}   \label{lem:Tn.twist}
   Let $T: \Omega \toi $ be a twist map and $\tilde T$ its lifting to ${\mathbb R}\times [\minus 1,1]$.
If $T$ is totally integrable, for any given $n\ge 1$ and every {$s$}, the projection onto the first coordinate map
    $$
    \rho \mapsto{\Pi}\bigl(\widetilde T^{\,n}(s,\rho)\bigr) 
    $$
is an  increasing function.
\end{lem}

\begin{proof}
The proof is by induction on $n$. For $n=1$ the statement is simply the twist condition. 
Let us assume that the result holds for some $n=k$. Now we consider arbitrary $s_0$ and $\rho_0< \hat \rho_0$. Integrability implies that there exist invariant curves
$
\eta=\graf(\rho)$ and $\hat \eta=\graf(\hat \rho)
$
such that $(s_0,\rho_0 = \rho(s_0) )\in \eta$ and $(s_0,\hat \rho_0 = \hat \rho(s_0))\in \hat \eta$. 
As argued in Remark~\ref{obs:disjuntas}, we can assume that 
$\rho(s)\le{\hat \rho}(s),   \forall s$. 

Let $(s_i,\rho_i)$ and   $(\hat s_i, \hat \rho_i)$ denote the iterates of  $(s_0,\rho_0)$ and   $( s_0, \hat \rho_0)$ repectively.
We have that $\rho_i = \rho(s_i)$ and  $\hat \rho_i = \hat  \rho(\hat s_i)$ 
 As $\rho_0 < \hat \rho_0$, by the induction hypothesis,
    $$
    s_{k}={\Pi}\bigl(\widetilde T^{\,k}(s_0,\rho_0)\bigr)
    \le
    {\Pi}\bigl(\widetilde T^{\,k}(s_0,\hat \rho_0)\bigr) = \hat s_{k}
    $$
Now, we consider the points
$(s_{k},\rho_k) \in \eta$ and $(s_{k},\hat \rho(s_k)) \in \hat \eta$ , on the same vertical. 
Since $ \rho_k =  \rho(s_k) <  \hat \rho (s_k)$, the twist condition, assumed by induction, yelds 
$$
s_{k+1} = {\Pi}\bigl( \widetilde T(s_{k}, \rho_k)\bigr)
\le
{\Pi}\bigl(\widetilde T(s_{k},\hat \rho(s_k)\bigr).
    $$
we want to show that $\hat s_{k+1} =  {\Pi}\bigl( \widetilde T(\hat s_{k}, \hat \rho(\hat s_k))\bigr) > s_{k+1}$ (see Figure~\ref{fig:lemab2}).

\begin{figure}[h]
\begin{center}\includegraphics[height = 5cm]{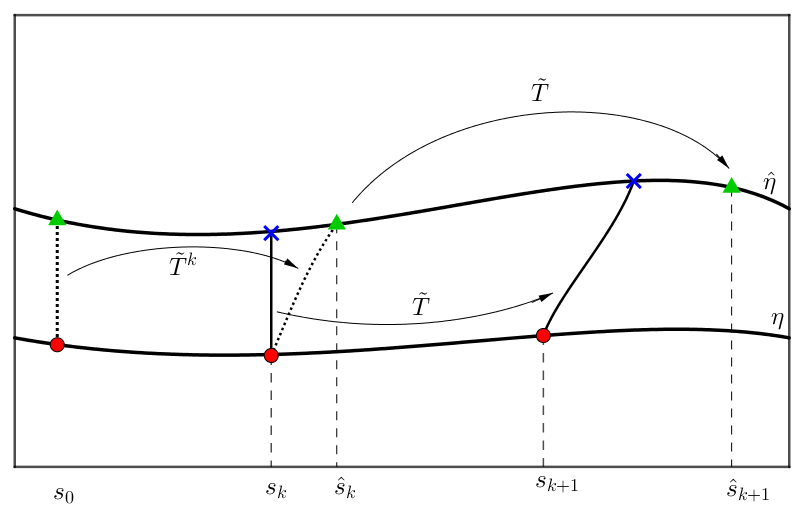}\end{center}
\caption{Proof of Lema~\ref{lem:Tn.twist}}
\label{fig:lemab2}
\end{figure}

As $(s_k,\hat \rho(s_k))$ and $(\hat s_k,\hat \rho(\hat s_k))$ lie on the same invariant curve $\hat \eta$ and $s_k < \hat s_k$, the ordering prescribed by Birkhoff's Theorem implies that
$$
{\Pi}\bigl(\widetilde T(s_{k},\hat \rho(s_k)\bigr) <  
{\Pi} \bigl(\widetilde T(\hat s_{k},\hat \rho(\hat s_k)\bigr) = \hat s_{k+1}
$$
Combining the two inequalities 
$$
s_{k+1} = {\Pi}\bigl( \widetilde T(s_{k}, \rho_k)\bigr) \le
{\Pi}\bigl(\widetilde T(s_{k},\hat \rho(s_k)\bigr) <  
{\Pi} \bigl(\widetilde T(\hat s_{k},\hat \rho(\hat s_k)\bigr) = \hat s_{k+1}
$$
and the induction is complete.
\end{proof}

%%%%%%%%%%%%%%%%%%%%%%%
% Teorema 1 curvas ressonantes
%%%%%%%%%%%%%%%%%%%%%%%%%%%%%%%%
We will say that a rational invariant curve  is resonant if all its points are periodic. 
This means that there exist integers $0 < p <q$  such that $T^{q}(s,\rho ) = (s,\rho)$ and 
$\widetilde T^q(s,\rho ) = (s+p,\rho)$  for every $(s,\rho) \in \eta$. 
The rotation number of a resonant curve is of course the rational number $\frac pq$.

\begin{thm}
\label{teo:se.integravel.curvas.racionais.ressonantes}
 Let $T$ be a positive twist map of class $\mathscr C^{k}$, $k \ge 1$, defined on
the cylinder  $\Omega = \mathbb S^{1} \times [\minus 1,1]$ and preserving both area and orientation.
If $T$ is  totally integrable then every invariant curve with rational rotation number is resonant. 
Moreover, no two distinct invariant curves can have the same rational rotation number.
\end{thm}

\begin{proof}
Let $0<\dfrac pq<1$ be rational and fix {$s\in\mathbb R$}. 
 By Lemma~\ref{lem:Tn.twist}, the map 
    $
        \rho \mapsto{\Pi}\bigl(\widetilde T^{\,q}(s,\rho)\bigr)
    $
is strictly increasing. Moreover,
$$
        \widetilde T^{\,q}(s,\minus 1)=(s, \minus 1),
        \qquad
        \widetilde T^{\,q}(s,1)=(s+q ,1).
$$
By the Intermediate Value Theorem, there exists a unique $\rho(s)\in ( \minus 1,1)$
such that
    $$
       {\Pi}\bigl(\widetilde T^{\,q}(s,\rho(s))\bigr)
        =
        s+p \implies \Pi\bigl(T^{\,q}(s,\rho(s))\bigr) = s
    $$
Let us consider $T^q(s,\rho(s)) = (s, \rho_q)$
and assume that $\rho_q \ne \rho(s)$, i.e.,  
the two points lie on the same vertical line but have distinct second coordinates. 
This contradicts the fact that invariant rotational curves are graphs, as guaranteed by Birkhoff's Theorem. 
Therefore we must have  $\rho_q=\rho(s)$, and $(s,\rho(s))$ is a periodic point of period $\frac pq$. % rotation number $\frac pq$.

It is clear that $\rho(s)$, as determined above, varies continuously with $s$ so the set  $ \eta = \{ (s, \rho(s)  , s \in \mathbb S^{1} \} = \graf(\rho)$ is a rotational invariant curve whose points are all $\frac pq$-periodic.
% i.e., $\eta$ is a resonant invariant curve of rotation number $\frac pq$.

Suppose now that there exists another invariant curve $\hat \eta$ with rotation number $\frac pq$.  
Since every rational invariant contains at least one periodic point, $\hat \eta$ must intersect $\eta$, as the later contains all $\frac pq$-periodic points. 
Let $(s_0, \rho(s_0))$ be an intersection point and consider, for some arbitrary $s^* < s_0$, the triangular region delimited by  $\hat \eta$ and $\eta$ in the interval  $s \in (s^*,s_0)$
(see Figure~\ref{fig:unicidade}).The image of this region under $T^q$ would have a different area from the original one.

\begin{figure}[h]
\begin{center} \includegraphics[height = 5cm]{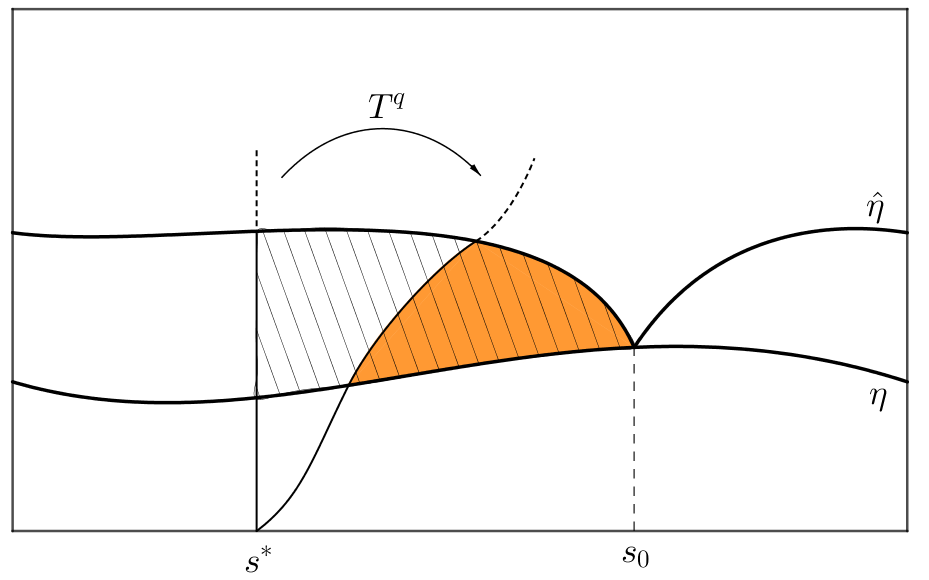} \end{center}
\caption{Uniqueness of rational invariant curves}
\label{fig:unicidade}
\end{figure}
We conclude therefore that any rational invariant curve is uniquely determined by its rotation number $\frac pq$ and composed entirely of $\frac pq$-periodic points.
\end{proof}
%%%%%%%%%%%%%%%%%%%%%%%%%%%%%%%%%%%%%%%%%%%%%
%%%%%%%%%%%%%%%%%%%%%%%%%%%%%%%%%%%%%%%%%%%%%%%%
{
In fact, it is also true that there is a  unique invariant curve for every irrational rotation number in   $(0,1)$
 (see \cite{ragazzo} and references therein).
}
%%%%%%%%%%%%%%%%%%%%%%%%%%%%%%%%%%%%%%
%%%%%%%%%%%%%%%%%%%%%%%%%%%%%%%%%%%%%%%%%%
% Teorema 2: regulraidade
%%%%%%%%%%%%%%%%%%%%%%%%%%%%%%%

 \begin{thm}
\label{teo:se.integravel.curvas.invariantes.suaves}
A rational invariant curve of a totally integrable twist $\mathscr C^k$  map is also  $\mathscr C^k$. 
 \end{thm}
\begin{proof}
Let us consider a given rational curve $\eta = \graf(\rho)$ of rotation number $\frac pq$ and define
$$ F(s, \rho)  =\Pi \left( \widetilde T^q(s,\rho) \right)- s - p$$
The invariant curve then satisfies $F(s,\rho(s)) = 0$. The idea is that the Implicit Function Theorem would imply that the solution has the same regularity of $F$ (or $T$). 
The issue is that Lemma~\ref{lem:Tn.twist} guaranties that $\partial_2 F>0 $ on a dense and open subset of the curve, but this derivative may still vanish at some points. We will show that this is not the case.

The observation above implies that we have an open and dense set of points on the invariant curve $\eta$ where the function $\rho$ defining the curve is $\mathscr C^k$. At each of these points, the tangent map $D\widetilde T^q$ has an eigenvector of eigenvalue 1 tangent to the curve. 
%Indeed, this linear map can be neither elliptic nor hyperbolic. 
Since the vertical direction is not an eigenvector, this linear map cannot be the identity and thus is parabolic (remember that $\det D\widetilde T = 1$).
The continuity of $D\widetilde T$ implies that, by taking limits along points on $\eta$ where $\partial_2 F >0$, one obtains an eigenvector with eigenvalue 1 at every point of the curve, including those where $\partial_2 F$ could vanish.
Since Birkhoff's Theorem guarantees that $\eta$ is Lipschitz, these limiting eigenvectors cannot be vertical.

Let $(s_1,\rho_1)$, $(s_2, \rho_2), ...$ be the (periodic) orbit of $(s_0, \rho_0) \in \eta$ under $\tilde T$.
Using the eigenvectors identified above and the vertical as a basis for the tangent space at each point $(s_k,\rho_k)$, the tangent map $D\tilde T^q {(s_0,\rho_0)}$
 is written as the product of upper triangular matrices 
$$  DT(s_k,\rho_k)= 
 \left (\begin{matrix}
     1 & \partial_2 S(s_k,\rho_k) \\
     0 & 1
 \end{matrix} \right)
$$
Now, as $T$ is a twist map,  $\partial_2 S(s_k,\rho_k)$ is strictly positive for all points in $\eta$ (in fact in $\Omega$) and, as 
$$D\tilde T^q {(s_0,\rho_0)} = 
 \left (\begin{matrix}
     1 & \partial_2 F(s_0,\rho_0) \\
     0 & 1
 \end{matrix} \right)
$$
so is $ \partial_2 F(s_0,\rho_0)$.

The key point in this proof is the existence of the eigenvectors everywhere on the curve and not only where we can show it its differentiable.
This argument was used in the proof of Lemma~2 in \cite{pinto2013non}.
\end{proof}

%%%%%%%%%%%%%%%%%%%%%%%%%%%%%%%%%%%%%%%%%%
%%%%%%%%%%%%%%%%%%%%%%%%%%%%%%%%%%%%%%%%%%
%%%%%%%%%%%%%%%%%%%%%%%%%%%%%%%%%%%%%%%%%%
%%%%%%%%%%%%%%%%%%%%%%%%%%%%%%%%%

\begin{ack}
This work originated from the thesis of C.H. Vieira Morais \cite{cassiotese} which was financed by the
Coordenação de Aperfeiçoamento de Pessoal de Nível Superior (CAPES), Brasil.
We are very grateful to M. J. Dias Carneiro for his interest in this work and for many valuable discussions.
\end{ack}

\bibliographystyle{abbrv}%{alpha,plain}
\bibliography{00-gc-refs}

@book{cassiotese,
  title={Curvas invariantes de bilhares convexos em superf\'\i cies},
  author={Vieira Morais, C\'assio Henrique},
  publisher= {PhD Thesis, UFMG},
  year={2021}
}

@misc{circulo,
   author={Sylvie {Oliffson Kamphorst} and  S{\^o}nia {Pinto-de-Carvalho} and C{\'a}ssio Henrique {Vieira Morais}},
  title  = {({N}on) integrable circular billiards},
  year   = {2026},
  howpublished={arXiv:2612.34771 [math.DS]},
 note = {Preprint}
}

@article{arnaud2023weak,
  title={Weak {KAM} solutions and minimizing orbits of twist maps},
  author={Arnaud, Marie-Claude and Zavidovique, Maxime},
  journal={Transactions of the American Mathematical Society},
  volume={376},
  number={11},
  pages={8129--8171},
  year={2023}
}

@incollection{bangert,
author={Bangert, Victor},
editor={Kirchgraber, Urs and Walther, Hans-Otto},
title={Mather sets for twist maps and geodesics on tori},
bookTitle={Dynamics Reported},
volume={1},
year={1988},
publisher={Vieweg+Teubner Verlag},
address={Wiesbaden},
pages={1--56},
doi={10.1007/978-3-322-96656-8_1},
url={https://doi.org/10.1007/978-3-322-96656-8_1},
isbn      = {978-3-519-02150-6}
}

@book{herman1983,
  title={Sur les courbes invariantes par les diff{\'e}omorphismes de l'anneau},
  author={Herman, Michael R.},
  series={Ast{\'e}risque},
  volume={103-104},
  publisher={Soci{\'e}t{\'e} Math{\'e}matique de France},
  year={1983},
  language={french}
}

@book{lecalvez1991,
  title={Propri{\'e}t{\'e}s dynamiques des diff{\'e}omorphismes de l'anneau et du tore},
  author={{Le Calvez}, Patrice},
  series={Ast{\'e}risque},
  volume={204},
  publisher={Soci{\'e}t{\'e} Math{\'e}matique de France},
  year={1991},
  language={french}
}

@book{lecalvez1990,
author = {{Le Calvez}, Patrice },
     title = {{\'E}tude topologique des applications d{\'e}viant la verticale},
     series= {Ensaios Matem\'aticos},
     volume = {2},
     year = {1990},
publisher = {Sociedade Brasileira de Matemática },
     url = {http://dml.mathdoc.fr/item/PPN519087356_0002+dmdlog6}
}

@incollection{mather1994,
author={Mather, John N. and Forni, Giovanni},
editor={Graffi, Sandro},
title={Action minimizing orbits in hamiltomian systems},
bookTitle={Transition to Chaos in Classical and Quantum Mechanics},
series = {Lecture Notes in Mathematics},
volume = {1589},
year={1994},
publisher={Springer},
address={Berlin, Heidelberg},
pages={92--186},
doi={10.1007/BFb0074076},
url={https://doi.org/10.1007/BFb0074076}
}

@article{meiss,
  title = {Symplectic maps, variational principles, and transport},
  author = {Meiss, J. D.},
  journal = {Rev. Mod. Phys.},
  volume = {64},
  issue = {3},
  pages = {795--848},
  numpages = {0},
  year = {1992},
  month = {Jul},
  publisher = {American Physical Society},
  doi = {10.1103/RevModPhys.64.795},
  url = {https://link.aps.org/doi/10.1103/RevModPhys.64.795}
}

@book{ragazzo,
  author    = {Ragazzo, Clodoaldo Grotta and {Dias Carneiro}, M{\'a}rio Jorge and Addas-Zanata, Salvador},
  title     = {Introdu{\c{c}}{\~a}o {\`a} din{\^a}mica de aplica{\c{c}}{\~o}es do tipo twist},
  publisher = {IMPA},
  year      = {2005},
  series    = {Publicações Matemáticas},
  volume={20},
  address   = {Rio de Janeiro},
  isbn      = {85-244-0233-0}
}

@book{tabachnikov2005geometry,
  title={Geometry and billiards},
  author={Tabachnikov, Serge},
  series={Student Mathematical Library},
  volume={30},
  year={2005},
  publisher={American Mathematical Society},
  address={Providence, RI},
  isbn={978-0-8218-3919-5}
}

@book{gole2001symplectic,
  title={Symplectic twist maps: global variational techniques},
  author={Gol{\'e}, Christophe},
  series={Advanced Series in Nonlinear Dynamics},
  volume={18},
  year={2001},
  publisher={World Scientific Publishing Company},
  address={Singapore},
  isbn={978-9810205898}
}

@article{desimoi2026,
  title={Yet another characterization of {B}irkhoff billiards inside discs},
  author={Czudek, Klaudiusz and De Simoi, Jacopo and Gad, Andrew and Poon, Marco},
  journal={arXiv preprint arXiv:2603.16468},
  year={2026}
}

@misc{tao,
  author = {Tao, Terence},
 title        = {Lecture 1: Flows on {R}iemannian manifolds},
   howpublished = {\url{https://terrytao.wordpress.com/2008/03/28/285g-lecture-1-ricci-flow/}},
  year         = {2008},
  note         = {Blog post on \textit{What's New}, Lecture notes for course 285G},
  urldate = {2025-02-19}
}

@book{arnold,
  author    = {Arnold, Vladimir I.},
  title     = {Mathematical methods of classical mechanics},
  series    = {Graduate Texts in Mathematics},
  volume    = {60},
  edition   = {2},
  publisher = {Springer},
  address   = {New York},
  year      = {1989},
  doi       = {10.1007/978-1-4757-2063-1}
}

@article{whittemore,
  title={A note on geodesic circles},
  author={Whittemore, James K},
  journal={Annals of Mathematics},
  volume={3},
  number={1/4},
  pages={21--24},
  year={1901},
  publisher={JSTOR}
}

@article{oticos,
      title={Optical billiards}, 
      author={Sylvie {Oliffson Kamphorst} and  S{\^o}nia {Pinto-de-Carvalho} and C{\'a}ssio Henrique {Vieira Morais}},
  journal   = {Matem{\'a}tica Contempor{\^a}nea},
  year      = {2026},
 publisher={Springer},
  doi       = {10.1007/s44425-026-00051-w},
  url       = {https://doi.org/10.1007/s44425-026-00051-w}
}

@article{birkhoff1927,
  title={On the periodic motions of dynamical systems},
  author={Birkhoff, George D},
  journal={Acta Mathematica},
  volume={50},
  number={1},
  pages={359--379},
  year={1927},
  publisher={Springer}
}

@book{birkhoffDynSys,
  author    = {George David Birkhoff},
  title     = {Dynamical systems},
  series     = {American Mathematical Society Colloquium Publications},
  volume     = {9},
  publisher  = {American Mathematical Society},
  address    = {Providence, RI},
  year       = {1927}
}

@article{arnaud2009three,
  title={Three results on the regularity of the curves that are invariant by an exact symplectic twist map},
  author={Arnaud, Marie-Claude},
  journal={Publications Math{\'e}matiques de l'IH{\'E}S},
  volume={109},
  pages={1--17},
  year={2009}
}

@article{bialy1993convex,
  title={Convex billiards and a theorem by {E. Hopf}},
  author={Bialy, Misha},
  journal={Mathematische Zeitschrift},
  volume={214},
  pages={147--154},
  year={1993},
  publisher={Springer}
}

@article{bialy2013hopf,
  title={Hopf rigidity for convex billiards on the hemisphere and hyperbolic plane},
  author={Bialy, Misha},
  journal={Discrete and Continuous Dynamical Systems},
  volume={33},
  number={9},
  pages={3903--3913},
  year={2013}
}

@article{biasi2008implicit,
author = {Carlos Biasi and Carlos Gutierrez and Edivaldo L. dos Santos},
title = {{The implicit function theorem for continuous functions}},
volume = {32},
journal = {Topological Methods in Nonlinear Analysis},
number = {1},
publisher = {Nicolaus Copernicus University in Toruń, Juliusz Schauder Center for Nonlinear Studies},
pages = {177 -- 185},
year = {2008}
}

@book{lee2006riemannian,
  title={Riemannian manifolds: an introduction to curvature},
  author={Lee, John M},
  volume={176},
  year={2006},
  publisher={Springer Science \& Business Media}
}

@article{ramirez2006break,
  title={Break-up of resonant invariant curves in billiards and dual billiards associated to perturbed circular tables},
  author={Ram{\'\i}rez-Ros, Rafael},
  journal={{Physica D}: Nonlinear Phenomena},
  volume={214},
  number={1},
  pages={78--87},
  year={2006},
  publisher={Elsevier}
}

@article{wojtkowski1994two,
  title={Two applications of {J}acobi fields to the billiard ball problem},
  author={Wojtkowski, Maciej P},
  journal={Journal of Differential Geometry},
  volume={40},
  number={1},
  pages={155--164},
  year={1994},
  publisher={Lehigh University}
}

@article{morais2024twist,
doi = {10.1088/1361-6544/ad814e},
url = {https://dx.doi.org/10.1088/1361-6544/ad814e},
year = {2024},
publisher = {IOP Publishing},
volume = {37},
number = {11},
pages = {115020},
author = {{Dias Carneiro}, M\'ario Jorge and {Oliffson Kamphorst}, Sylvie and {Pinto-de-Carvalho}, S\^onia and {Vieira Morais}, C\'assio Henrique},
title = {On the role of the surface geometry in convex billiards},
journal = {Nonlinearity}
}

@article{pinto2013non,
  title={Non-persistence of resonant caustics in perturbed elliptic billiards},
  author={{Pinto-de-Carvalho}, S\^onia and Ram{\'\i}rez-Ros, Rafael},
  journal={Ergodic Theory and Dynamical Systems},
  volume={33},
  number={6},
  pages={1876--1890},
  year={2013},
  publisher={Cambridge University Press}
}

\end{document}